\documentclass[11pt,reqno]{amsart}

\makeatletter
\@ifundefined{subjclassname@2020}{%
  \@namedef{subjclassname@2020}{\textup{2020} Mathematics Subject Classification}}{}
\makeatother
\usepackage[margin=1in]{geometry}
\usepackage{amsmath,amsthm}
\usepackage{etoolbox}

\usepackage{amssymb,mathtools}
\usepackage{enumitem}
\usepackage[dvipsnames]{xcolor}
\usepackage[expansion=false]{microtype}
\usepackage[pagebackref=true,colorlinks=true,linkcolor=blue!60!black,citecolor=blue!60!black,urlcolor=blue!60!black]{hyperref}
\renewcommand*{\backrefalt}[4]{\ifcase #1 \or #2\else #2\fi}

\numberwithin{equation}{section}
\newtheorem{theorem}{Theorem}[section]
\newtheorem{proposition}[theorem]{Proposition}
\newtheorem{lemma}[theorem]{Lemma}
\newtheorem{corollary}[theorem]{Corollary}
\newtheorem*{theoremA}{Theorem A}
\newtheorem*{theoremB}{Theorem B}
\newtheorem*{theoremC}{Theorem C}
\newtheorem*{theoremD}{Theorem D}
\theoremstyle{definition}
\newtheorem{definition}[theorem]{Definition}
\newtheorem{example}[theorem]{Example}
\newtheorem{examples}[theorem]{Examples}

\newtheorem{remark}[theorem]{Remark}

\AtBeginEnvironment{example}{\pushQED{\qed}}
\AtEndEnvironment{example}{\popQED}
\AtBeginEnvironment{examples}{\pushQED{\qed}}
\AtEndEnvironment{examples}{\popQED}
\AtBeginEnvironment{remark}{\pushQED{\qed}}
\AtEndEnvironment{remark}{\popQED}
\AtBeginEnvironment{remarks}{\pushQED{\qed}}
\AtEndEnvironment{remarks}{\popQED}

\newcommand{\kk}{\Bbbk}
\newcommand{\NN}{\mathbb{N}}
\newcommand{\rt}{\triangleright}
\newcommand{\lt}{\triangleleft}
\newcommand{\HA}{\mathcal{HA}}
\newcommand{\C}{\mathcal{C}}
\newcommand{\DM}{\mathcal{DM}}
\newcommand{\Der}{\mathrm{Der}}
\newcommand{\fh}{\mathfrak{h}}
\newcommand{\fg}{\mathfrak{g}}
\newcommand{\fk}{\mathfrak{k}}
\newcommand{\fm}{\mathfrak{m}}
\newcommand{\fb}{\mathfrak{b}}
\newcommand{\pr}{\pi}
\newcommand{\Id}{\mathrm{Id}}

\title{Every finite-dimensional Lie algebra is a deformation of the abelian Lie algebra}

\author{A.L. Agore}

\begin{document}

\newcommand{\Addresses}{{
  \bigskip
  \footnotesize


  \textsc{Simion Stoilow Institute of Mathematics of the Romanian Academy, P.O. Box 1-764, 014700 Bucharest, Romania}
  \par\nopagebreak
  \textsc{and Vrije Universiteit Brussel, Pleinlaan 2, B-1050 Brussels, Belgium}
  \par\nopagebreak
  \textit{E-mail address}: \texttt{ana.agore@gmail.com, ana.agore@vub.be}
  }}

\begin{abstract}
Let $W_n$ denote the Lie algebra of formal vector fields in $n$ variables over a field $\kk$ of characteristic zero and $L_0$ its subalgebra of vector fields vanishing at the origin. We show that the complements of $L_0$ in $W_n$ are, up to isomorphism, precisely the $n$-dimensional Lie algebras. The Lie bracket of any $n$-dimensional Lie algebra is thereby described as a deformation of the abelian Lie algebra of constant vector fields using deformation maps, a notion that generalizes the Chevalley--Eilenberg $1$-cocycles. Moreover, isomorphic complements are conjugate by a formal change of coordinates, and every isomorphism between them is induced by a unique formal change of coordinates. Similar results hold for universal enveloping algebras, but not for finite-dimensional Hopf algebras: in general, no factorization of a Hopf algebra has all $n$-dimensional Hopf algebras as complements. Finally, we show that the deformation maps with values in the linear vector fields correspond bijectively to the right-symmetric algebra structures on $\kk^n$ and to the relative Rota--Baxter operators of weight zero on $\mathfrak{gl}_n(\kk)$ with respect to its natural module $\kk^n$. The Lie algebras they realize are exactly those admitting a left-symmetric (pre-Lie) structure.
\end{abstract}


\maketitle

\section{Introduction}\label{sec:intro}
Arising naturally from the factorization problem (see, for instance, \cite{LW90, T}), the classification of complements as introduced in \cite{AM13, AM15} aims to describe and classify all possible complements of a given subobject $A$ within a fixed object $E$ of a category $\C$. For $\C$ being the category of groups, the author and Militaru proved \cite[Corollary~3.2]{AM15} that the factorization $S_n=S_{n-1}C_n$ is universal: in other words, every group of order $n$ is isomorphic to an $r$-deformation of the cyclic group $C_n$, for some deformation map $r\colon C_n\to S_{n-1}$, a notion that generalizes Hilbert's crossed homomorphisms (non-abelian $1$-cocycles in Serre's terminology). The isomorphism classes of complements are shown to be in bijection with a set of equivalence classes of deformation maps whose cardinality, denoted by $[E:A]^f$, is called the factorization index of $A$ in $E$. Furthermore, the factorization index $[S_n:S_{n-1}]^f$ equals the number of isomorphism types of groups of order $n$. In this paper we develop the corresponding theory for Lie algebras over a field $\kk$ of characteristic zero. The role of $S_n$ is played by the Lie algebra of formal vector fields
\[
W_n=\Der_\kk(R),\qquad R=\kk[[t_1,\dots,t_n]],
\]
while the roles of $S_{n-1}$ and $C_n$ are played by the subalgebra $L_0$ of vector fields vanishing at the origin and the abelian subalgebra $\fh_0=\operatorname{span}_\kk\{\partial_1,\dots,\partial_n\}$ of constant vector fields, respectively. Indeed, $L_0$ is the Lie algebra of derivations of $R$ preserving $\fm= (t_{1}, t_{2}, \dots, t_{n})$, that is, of infinitesimal formal changes of coordinates fixing the origin. From this point of view, $L_{0}$ can be seen as the Lie algebra counterpart of the point stabilizer $S_{n-1}$. 
The analogue of Cayley's embedding for groups in the Lie algebra setting is the formal vector field representation \eqref{eq:rho}: an $n$-dimensional Lie algebra $\fh$ acts by derivations on the dual $U(\fh)^*$ of its universal enveloping algebra, via right translations, and $U(\fh)^*\cong R$. Through this representation, every $n$-dimensional Lie algebra $\fh$ is realized as an $L_0$-complement of $W_n$. Furthermore, we will provide an explicit formula for the bracket of an arbitrary $n$-dimensional Lie algebra as a deformation of the abelian bracket on $\fh_{0}$ in terms of deformation maps of the canonical matched pair $(L_0,\fh_0,\rt,\lt)$ associated with the factorization $W_n=L_0\oplus\fh_0$. The precise statement is Theorem~A below. Additional details, including any undefined terminology, are provided in Section~\ref{sec:prelim}.
\begin{theoremA}
Let $(L_0,\fh_0,\rt,\lt)$ be the canonical matched pair of the factorization $W_n=L_0\oplus\fh_0$.
\begin{enumerate}[label=\textup{(\arabic*)}]
\item A Lie algebra is isomorphic to an $L_0$-complement of $W_n$ if and only if it is $n$-dimensional.
\item Every $n$-dimensional Lie algebra is isomorphic to $(\fh_0)_r$ for a deformation map $r:\fh_0\to L_0$. Writing $r(\partial_i)=\sum_{q=1}^nX_i^q\partial_q$, the deformed Lie bracket on $(\fh_0)_r$ is
\[
[\partial_i,\partial_j]_r=\sum_{q=1}^n\big(\partial_iX_j^q-\partial_jX_i^q\big)(0)\,\partial_q .
\]
\item The factorization index $[W_n:L_0]^f$ equals the number of isomorphism types of $n$-dimensional Lie algebras over $\kk$.
\end{enumerate}
\end{theoremA}

Passing to enveloping algebras and using the Cartier--Kostant structure theorem, we obtain a similar result, Theorem~\ref{thm:C}, stated below as Theorem~B. Note, however, that there is no universal factorization for arbitrary finite-dimensional Hopf algebras, as explained in Remark~\ref{prop:nohopfuniversal}.

\begin{theoremB}
The $U(L_0)$-complements of the Hopf algebra $U(W_n)$ are exactly the Hopf subalgebras $U(\fh')$ with $\fh'$ an $L_0$-complement of $W_n$. In particular, they are, up to isomorphism, the enveloping algebras of the $n$-dimensional Lie algebras: each of them is isomorphic to an $r$-deformation of the polynomial Hopf algebra $U(\fh_0)=\kk[\partial_1,\dots,\partial_n]$ and $[U(W_n):U(L_0)]^f=[W_n:L_0]^f$.
\end{theoremB}

Moreover, isomorphic regular subgroups of $S_n$ are conjugate (see \cite[Lemma~1.6B]{DM} and Section~\ref{sec:conjugacy}). We establish the analogue of this result for Lie algebras in Theorem~\ref{thm:conjugacy} and Corollary~\ref{cor:torsor}. Let $\operatorname{Aut}(R)$ be the group of $\kk$-algebra automorphisms of $R$, and let $\operatorname{Aut}_1(R)$ be its normal subgroup of automorphisms tangent to the identity, i.e.\ such that $\varphi(t_i)-t_i\in\fm^2$ for all $i \in \{1,\dots, n\}$. Then $\operatorname{Aut}(R)$ acts on $W_n$ by conjugation, $D\mapsto\varphi\circ D\circ\varphi^{-1}$, and this action preserves $L_0$. Given a deformation map $r$, we write $Y_i^r=\partial_i+r(\partial_i)$ and we have an action of $\operatorname{Aut}_1(R)$ on deformation maps given by $(\varphi\cdot r)(\partial_i)=\varphi\circ Y_i^r\circ\varphi^{-1}-\partial_i$. Our results can be summarized as follows:

\begin{theoremC}
Two $L_0$-complements of $W_n$ are isomorphic if and only if they are conjugate under $\operatorname{Aut}(R)$, and every isomorphism between them is induced by a unique element of $\operatorname{Aut}(R)$. Two deformation maps $r,r'\colon\fh_0\to L_0$ have the same deformed bracket if and only if they are conjugate under $\operatorname{Aut}_1(R)$. In particular, $\operatorname{Aut}_1(R)$ acts freely on the set of deformation maps, and its orbits are exactly the sets of deformation maps with a given deformed bracket.
\end{theoremC}

Theorem~C shows that the equivalence relation on deformation maps introduced abstractly in \cite{AM13} has a concrete geometric meaning in our setting: two deformation maps have the same deformed bracket if and only if they are related by a formal change of coordinates tangent to the identity, and two deformation maps are equivalent if and only if the corresponding complements are conjugate under $\operatorname{Aut}(R)$ (Theorem~\ref{thm:conjugacy}(2) and Corollary~\ref{cor:torsor}). This is the precise analogue of the fact that isomorphic regular subgroups of $S_n$ are conjugate.

Deformation maps \cite[Definition 4.1]{AM13} have been shown to provide a unifying framework for several classical notions in the theory of Lie algebras. For instance, given a matched pair of Lie algebras $(\fg,\fh,\rt,\lt)$, if $\fg$ is abelian and the action $\lt$ is trivial, deformation maps are precisely the Chevalley--Eilenberg $1$-cocycles $Z^1(\fh,\fg)$, and in general the deformation map condition is a non-linear extension of the cocycle condition. Furthermore, if $V$ is a left $\fg$-Lie module, the deformation maps $V\to\fg$ of the semidirect product $\fg\ltimes V$, seen as the bicrossed product of the matched pair in which $V$ acts trivially on $\fg$, are exactly the $\mathcal O$-operators, i.e.\ the relative Rota--Baxter operators of weight zero (see Section~\ref{ssec:mp}). Moreover, relative Rota--Baxter operators of weight $\lambda$ are deformation maps of action Lie algebras $\fg\ltimes\fh$ \cite[Examples~2.4 and~4.3]{JST}. More generally, the deformation maps of an arbitrary matched pair are the Maurer--Cartan elements of a differential graded Lie algebra \cite[Theorem~4.11 and Corollary~4.16]{JST}, and they carry a cohomology theory \cite[Proposition~4.22 and Definition~4.27]{JST}.

In the last part of the paper we consider \emph{affine deformation maps} (Definition~\ref{def:affine}): these are deformation maps $r\colon\fh_0\to L_0$ of the canonical matched pair $(L_0,\fh_0,\rt,\lt)$ whose values $r(\partial_1),\dots,r(\partial_n)$ are linear vector fields, i.e.\ vector fields whose coefficients are linear forms in $t_1,\dots,t_n$. In other words, an affine deformation map $r$ takes values in $W_n^{(0)}\cong\mathfrak{gl}_n(\kk)$ and the corresponding complement $\operatorname{span}_\kk\{\partial_i+r(\partial_i)\}$ consists of affine vector fields. We characterize the Lie algebras which arise from affine deformation maps in Theorem~\ref{thm:lsa} and Corollary~\ref{cor:aff}:

\begin{theoremD}
Let $(\fh,\, [-,\,-])$ be an $n$-dimensional Lie algebra. Then the following are equivalent:
\begin{enumerate}[label=\textup{(\roman*)}]
\item $\fh\cong(\fh_0)_r$ for an affine deformation map $r\colon\fh_0\to L_0$;
\item $\fh$ is isomorphic to a $W_n^{(0)}$-complement of $\mathfrak{aff}_n$;
\item $\fh$ admits a left-symmetric structure;
\item there is a relative Rota--Baxter operator of weight zero $T\colon\fh_0\to\mathfrak{gl}(\fh_0)$ with respect to the left $\mathfrak{gl}(\fh_0)$-Lie module $(\fh_0,\triangleright)$, with the natural action $A\triangleright x=A(x)$, such that $(\fh,\, [-,\,-])\cong(\fh_0,[-,-]_T)$, where $[u,v]_T=T(u)v-T(v)u$.
\end{enumerate}
Moreover, the factorization index $[\mathfrak{aff}_n:W_n^{(0)}]^f$ is the number of isomorphism types of $n$-dimensional Lie algebras admitting a left-symmetric structure, and $[\mathfrak{aff}_n:W_n^{(0)}]^f=[W_n:L_0]^f$. Both indices are equal to $1$ for $n=1$, to $2$ for $n=2$, and to the cardinality $|\kk|$ of $\kk$ for $n\ge3$.
\end{theoremD}

\medskip\noindent\textbf{Outline of the paper.}
Section~\ref{sec:prelim} sets up notation and recalls the necessary background. In particular, it recalls matched pairs of Lie and Hopf algebras, the classifying complements problem and its solution via deformation maps (Theorem~\ref{thm:AM}), Rota--Baxter operators, and the Lie algebra $W_n$ of formal vector fields.\\
Section~\ref{sec:proofA} introduces the Lie algebra factorization $W_n=L_0\oplus\fh_0$ and computes its canonical matched pair $(L_0,\fh_0,\rt,\lt)$ in Proposition~\ref{prop:actions}. Deformation maps are also described in coordinates (Proposition~\ref{prop:DMcoord}) and Theorem~A (Theorem~\ref{thm:A}) is proved. Moreover, the $L_0$-complements are characterized in terms of Lie--Rinehart algebras, and the Lie--Rinehart algebra $(R,W_n)$ is shown to be isomorphic to the action Lie--Rinehart algebra of every $n$-dimensional Lie algebra (Proposition~\ref{prop:LR}). The analogous result for universal enveloping algebras (Theorem~B) is established as Theorem~\ref{thm:C}, and it is proved that no universal factorization exists for finite-dimensional Hopf algebras (Remark~\ref{prop:nohopfuniversal}). The section concludes with explicit examples in low dimensions (Examples~\ref{ex:lowdim}).\\
Section~\ref{sec:coalgebra} records the dual results for Lie coalgebras. The main result is Corollary~\ref{cor:lie-coalg} which states that every $n$-dimensional Lie coalgebra is isomorphic to a deformation $(\fh_0^*,\delta_r)$ of the trivial Lie coalgebra $(\fh_0^*,0)$, for a deformation map $r\colon\fh_0\to L_0$ of the canonical matched pair $(L_0,\fh_0,\rt,\lt)$.\\
Section~\ref{sec:conjugacy} proves Theorem~C: two $L_0$-complements of $W_n$ are isomorphic if and only if they are conjugate under $\operatorname{Aut}(R)$, and every isomorphism is induced by a unique formal change of coordinates (Theorem~\ref{thm:conjugacy}). The group $\operatorname{Aut}_1(R)$ acts freely on the set of deformation maps, with corresponding orbits given by fixed deformed brackets (Corollary~\ref{cor:torsor}).\\
Section~\ref{sec:lsa} introduces affine deformation maps (Definition~\ref{def:affine}) and characterizes the Lie algebras they realize as those admitting a left-symmetric (pre-Lie) structure, establishing Theorem~D (Theorem~\ref{thm:lsa} and Corollary~\ref{cor:aff}). The bijection between affine deformation maps, right-symmetric algebra structures, and relative Rota--Baxter operators of weight zero is explicitly described. The section also computes the factorization indices $[\mathfrak{aff}_n:W_n^{(0)}]^f$ for all $n$ and discusses the relation between deformation maps and their linear truncations (Corollary~\ref{cor:linearization}).

\section{Preliminaries}\label{sec:prelim}

This section fixes notation and recalls useful facts from the literature that will be used throughout the paper. For all unexplained notions on Lie algebras we refer to \cite{Bourbaki}, and for Hopf algebras to \cite{Montgomery}.\\
In the sequel, $\kk$ is a field of characteristic zero, $\NN=\{0,1,2,\dots\}$, and for a multi-index $\alpha = (\alpha_{1}, \alpha_{2}, \dots, \alpha_{n})\in\NN^n$ with a non-zero $n \in \NN$ we write $t^\alpha=t_1^{\alpha_1}\cdots t_n^{\alpha_n}$. We denote by $\varepsilon_i$ the multi-index with $1$ in position $i$ and $0$ elsewhere; in particular, we have $t^{\varepsilon_{i}} = t_{i}$. The sum of multi-indices is defined componentwise and we call
 $|\alpha|=\sum_{i=1}^n\alpha_i$ the degree of the monomial $t^\alpha$. We also write $\alpha!=\prod_{i=1}^n\alpha_i!$ for the factorial of a multi-index, and $\beta\le\alpha$ if $\beta_i\le\alpha_i$ for all $i$; in this case we put $\binom{\alpha}{\beta}=\prod_{i=1}^n\binom{\alpha_i}{\beta_i}$. We denote by $\delta_{ij}$ the Kronecker symbol. For a non-zero $n \in \NN$, let $S_n$ and $C_{n}$ stand for the symmetric group on $\{1,\dots, n\}$ and the cyclic group of order $n$, respectively.\\
For a vector space $V$ we denote by $\operatorname{End}_\kk(V)$ the algebra of $\kk$-linear endomorphisms of $V$, by $\mathfrak{gl}(V)$ the Lie algebra $\operatorname{End}_\kk(V)$ with the commutator bracket $[S,T]=ST-TS$, and by $\Id_V$, or simply $\Id$ when there is no fear of confusion, the identity map of $V$. We write $M_n(\kk)$ for the algebra of $n\times n$ matrices over $\kk$, $\mathfrak{gl}_n(\kk)$ for the Lie algebra $M_n(\kk)$ with the commutator bracket, $GL_n(\kk)$ for the group of invertible $n\times n$ matrices, $I_n$ for the identity matrix, and $E_{pq}$ for the matrix units, where $E_{pq}$ is the matrix with $1$ in position $(p,q)$ and $0$ elsewhere. The elements of $\kk^n$ will be typically regarded as column vectors, $\{e_1,\dots,e_n\}$ denotes the standard basis of $\kk^n$, where $e_i$ is the column vector with $1$ in position $i$ and $0$ elsewhere, and matrices act on $\kk^n$ by left multiplication, so that $Ae_l=\sum_{q=1}^nA_{ql}e_q$ for $A=(A_{ql})\in M_n(\kk)$. The same notation $\{e_1,\dots,e_n\}$ is also used to designate a fixed basis of an $n$-dimensional Lie algebra, as in the PBW theorem we recall below. This convention is justified by the identification of the Lie algebra with $\kk^n$ induced by the chosen basis. For $m\ge1$, the Heisenberg Lie algebra $\mathfrak{hs}_{2m+1}$ is the $(2m+1)$-dimensional Lie algebra with $\kk$-basis $\{x_1,\dots,x_m,y_1,\dots,y_m,\,z\}$ whose only nonzero brackets of basis elements are $[x_i,y_i]=-[y_i,x_i]=z$ for all $1\le i\le m$. \\
The space of primitive elements of a bialgebra $B$ is defined as $P(B)=\{x\in B ~|~ \Delta(x)=x\otimes1+1\otimes x\}$. The universal enveloping algebra $U(\fg)$ of a Lie algebra $\fg$ is the tensor algebra of $\fg$ modulo the two-sided ideal generated by the elements $x\otimes y-y\otimes x-[x,y]$, for all $x,y\in\fg$. It is a cocommutative Hopf algebra whose coalgebra structure is defined such that the elements of $\fg$ are primitive and its antipode satisfies $S(x)=-x$ for $x\in\fg$. If $\fg$ is a finite-dimensional Lie algebra with $\kk$-basis $\{e_1,\dots,e_n\}$ then by the Poincar\'e--Birkhoff--Witt (PBW) theorem \cite[Ch.~I, \S2, no.~7, Corollary~3, p.~21]{Bourbaki}, the ordered monomials $e^\alpha=e_1^{\alpha_1}\cdots e_n^{\alpha_n}$ form a basis of $U(\fg)$. Furthermore, by \cite[Ch.~II, \S1, no.~5, formula~(12), p.~117]{Bourbaki} we have
\[
\Delta(e^\alpha)=\prod_{i=1}^n\big(e_i\otimes1+1\otimes e_i\big)^{\alpha_i}=\sum_{\beta,\gamma\in\NN^n,\ \beta+\gamma=\alpha}\binom{\alpha}{\beta}e^\beta\otimes e^\gamma,\qquad \varepsilon(e^\alpha)=\delta_{\alpha,0}.
\]
Hence, since we work in characteristic zero, the divided powers $E^{(\alpha)}=e^\alpha/\alpha!$ form a basis of $U(\fg)$ with (see \cite[Ch.~II, \S1, no.~5, formula~(16), p.~119]{Bourbaki})
\begin{equation}\label{eq:divided}
\Delta(E^{(\alpha)})=\sum_{\beta,\gamma\in\NN^n,\ \beta+\gamma=\alpha}E^{(\beta)}\otimes E^{(\gamma)} ,\qquad \varepsilon(E^{(\alpha)})=\delta_{\alpha,0}.
\end{equation}
Note that the symbol $\varepsilon$ is used in this paper with two different meanings: $\varepsilon_i$, with a numerical index $i\in\{1,\dots,n\}$, denotes the multi-index defined above, while $\varepsilon$ (sometimes with a subscript indicating the coalgebra, as in the definition of a matched pair of Hopf algebras from Section~\ref{ssec:mp}) denotes a counit. However, the meaning will always be clear from the context.

\subsection{Matched pairs and the classifying complements problem}\label{ssec:mp}
We recall from \cite{SM, AM13} the basics on matched pairs and the classifying complements problem for Lie algebras. 

A \emph{matched pair of Lie algebras} (\cite[Definition~8.3.1]{SM}) is a quadruple $(\fg, \fh,
\triangleright, \triangleleft)$, consisting of two Lie algebras $\fg$ and
$\fh$ such that $(\fg, \triangleright)$ is a left
$\fh$-Lie module, $(\fh, \triangleleft)$ is a right
$\fg$-Lie module and the following conditions are fulfilled for all $a$, $b \in \fg$, $x$, $y \in \fh$:
\begin{equation}\label{mpLie1}
x \triangleright [a, \, b] = [x \triangleright a, \,  b] + [a, \,
x \triangleright b] + (x \triangleleft a) \triangleright b - (x
\triangleleft b) \triangleright a,
 \end{equation}
\begin{equation}\label{mpLie2}
[x, \, y] \triangleleft a = [x,\, y \triangleleft a] + [x
\triangleleft a, \, y] + x \triangleleft (y \triangleright a) - y
\triangleleft (x \triangleright a).
\end{equation}
Any such matched pair of Lie algebras
$(\fg, \fh, \triangleright, \triangleleft)$ induces a new Lie algebra structure on the direct sum $\fg
\oplus \fh$, called the \emph{bicrossed product} of $\fg$
and $\fh$ and denoted by $\fg \bowtie
\fh$, with the bracket given by:
\begin{equation}\label{bracketmpLie}
[a+x,b+y] = \bigl([a, \, b] + x \triangleright b
- y \triangleright a \bigr) \oplus \bigl([x, \, y] +
x\triangleleft b - y \triangleleft a \bigr),
\end{equation}
for all $a$, $b \in \fg$, $x$, $y \in \fh$ (\cite[Proposition~8.3.2]{SM}). \\
The bicrossed product describes Lie algebras that \emph{factorize} through two subalgebras. More precisely, we say that a Lie algebra $\Xi$ \emph{factorizes through two Lie subalgebras} $\fg$ and $\fh$ if every element of $\Xi$ decomposes uniquely as the sum of an element of $\fg$ and an element of $\fh$. A Lie algebra $\Xi$ that factorizes through two Lie subalgebras $\fh$ and $\fg$ is in fact isomorphic to the bicrossed product of those subalgebras (\cite[Proposition~8.3.2]{SM}). Lie algebras with a factorization into two subalgebras appear in the literature under various names, including \emph{double Lie algebra} \cite[Definition~3.3]{LW90}, \emph{twilled extension} or \emph{twilled Lie algebra} \cite[\S1]{KSM88}.\\
Let $\fg\subseteq\Xi$ be a Lie subalgebra of $\Xi$. A \emph{$\fg$-complement} of $\Xi$ is another Lie subalgebra $\fh\subseteq\Xi$ such that $\Xi$ factorizes through $\fg$ and $\fh$. We fix one such $\fh$ and the corresponding projection maps $\pr_\fg\colon\Xi \to\fg$ and $\pr_\fh\colon\Xi\to\fh$. The \emph{canonical matched pair} $(\fg,\fh,\rt,\lt)$ is defined \cite[\S4]{AM13} (these actions are called \emph{induced representations} of a double Lie algebra in \cite[Theorem~3.9]{LW90}) as follows
\begin{equation}\label{eq:actions}
[x,a]=x\rt a+x\lt a,\qquad x\rt a=\pr_\fg[x,a]\in\fg,\quad x\lt a=\pr_\fh[x,a]\in\fh .
\end{equation}
Following \cite[Definition~4.1]{AM13}, a $\kk$-linear map $r: \fh \to \fg$ is called a \emph{deformation map} if the following compatibility holds for all $x$,
$y \in \fh$
\begin{equation}\label{eq:defmapcond}
r\bigl([x, \,y]\bigr) \, - \, \bigl[r(x), \, r(y)\bigr] = r \bigl(
\, y \triangleleft r(x) - x \triangleleft r(y) \, \bigr) + x
\triangleright r(y) - y \triangleright r(x).
\end{equation}
In particular, if $\fg$ is abelian and the action $\lt$ is trivial, i.e.\ $\Xi$ is the semidirect product of $\fh$ and the abelian ideal $\fg$, then the deformation maps are precisely the Chevalley--Eilenberg $1$-cocycles $r\in Z^1(\fh,\fg)$ (see \cite[\S23, (23.1)]{CE48}, where the coboundary is normalized by a factor $1/(q+1)$, which does not affect the cocycles; the $1$-cocycle condition appears explicitly as (25.1) in the proof of \cite[Theorem~25.1]{CE48}).

For a $\kk$-linear map $r:\fh\to\fg$ we denote $f_r(x)=r(x)+x$, $\widetilde\fh_r=f_r(\fh)$ and
\begin{equation}\label{eq:defmap}
[x,y]_r=[x,y]+x\lt r(y)-y\lt r(x).
\end{equation}
Two deformation maps $r,r'$ are called \emph{equivalent} and we write $r\sim r'$, if there is a $\kk$-linear automorphism $\sigma: \fh \to \fh$ such that $\sigma([x,y]_r)=[\sigma(x),\sigma(y)]_{r'}$ (\cite[Definition~4.4]{AM13}). We denote by $\DM(\fh,\fg\mid(\rt,\lt))$ the set of deformation maps and by $\HA^2(\fh,\fg\mid(\rt,\lt))$ its quotient by $\sim$.

We recall below, for further use, Theorems 4.2, 4.3, 4.5 from \cite{AM13}. However, part (2) of Theorem~\ref{thm:AM} differs slightly from the original statement of \cite[Theorem~4.3]{AM13}. The result, as formulated below, is implicit in the proof of \cite[Theorem~4.3]{AM13} but not explicitly stated. To justify our claim, we recall briefly the arguments used in loc.\ cit.

\begin{theorem}\label{thm:AM}
Let  $\fg \subseteq \Xi$ be a Lie subalgebra and $\fh$ a $\fg$-complement of $\Xi$. 
\begin{enumerate}[label=\textup{(\arabic*)}]
\item A $\kk$-linear map $r:\fh\to\fg$ is a deformation map if and only if $\widetilde\fh_r$ is a subalgebra of $\Xi$. In this case $\fh_r=(\fh,[\cdot,\cdot]_r)$ is a Lie algebra, $\widetilde\fh_r$ is a $\fg$-complement of $\Xi$ and $f_r:\fh_r\to\widetilde\fh_r$ is an isomorphism.
\item Every $\fg$-complement of $\Xi$ equals $\widetilde\fh_r$ for a unique deformation map $r$.
\item $r\mapsto[\widetilde\fh_r]$ induces a bijection between $\HA^2(\fh,\fg\mid(\rt,\lt))$ and the set of isomorphism classes of $\fg$-complements of $\Xi$. The factorization index $[\Xi:\fg]^f$ equals $|\HA^2(\fh,\fg\mid(\rt,\lt))|$, the number of isomorphism types of $\fg$-complements of $\Xi$.
\end{enumerate}
\end{theorem}
\begin{proof}
(1) If $r$ is a deformation map, the assertions follow from \cite[Theorem~4.2]{AM13}. The converse, that $r$ is a deformation map whenever $\widetilde\fh_r$ is a subalgebra of $\Xi$, is shown in the proof of \cite[Theorem~4.3]{AM13}, by comparing the $\fg$-components of the brackets (see (32) there).

(2) Let $\overline{\fh}$ be a $\fg$-complement of $\Xi$. Since $\Xi=\fg\oplus\fh=\fg\oplus\overline{\fh}$, there are unique $\kk$-linear maps
\[
u\colon\fh\to\fg,\qquad v\colon\fh\to\overline{\fh},\qquad t\colon\overline{\fh}\to\fg,\qquad w\colon\overline{\fh}\to\fh
\]
such that for all $x \in \fh$ and $y \in \overline{\fh}$ we have
\begin{equation*}
x=u(x)+v(x),\qquad y=t(y)+w(y).
\end{equation*}
The proof of \cite[Theorem~4.3]{AM13} then shows that $v$ and $w$ are mutually inverse and sets $r:=-u$. By definition of $u$ and $v$ we obtain $v(x)=x-u(x)=x+r(x)$ for all $x\in\fh$ which proves that $v=f_r$. Since $v\colon\fh\to\overline{\fh}$ is bijective 
\[
\overline{\fh}=v(\fh)=\{x+r(x) ~|~ x\in\fh\}=\widetilde\fh_r .
\]
As $\overline{\fh}$ is a Lie subalgebra of $\Xi$, it follows from (1) that $r$ is a deformation map. Assume $\overline{\fh}=\widetilde\fh_{r'}$ for another deformation map $r':\fh\to\fg$. Then for all $x\in\fh$ both $x+r(x)$ and $x+r'(x)$ belong to $\overline{\fh}$, and therefore $r(x)-r'(x)\in\overline{\fh}\cap\fg=\{0\}$. We can now conclude that $r=r'$, as desired.

(3) is \cite[Theorem~4.5]{AM13}.
\end{proof}
Deformation maps are closely related to Rota--Baxter operators which we recall for further use.\\
Let $\fg$ be a Lie algebra and $(V,\triangleright)$ a left $\fg$-Lie module. A \emph{relative Rota--Baxter operator of weight zero} (or \emph{$\mathcal O$-operator}) \cite[\S2, (2.11)--(2.13), p.~453]{Kupershmidt} is a linear map $T\colon V\to\fg$ such that
\[
[T(u),T(v)]=T\big(T(u)\triangleright v-T(v)\triangleright u\big)\qquad\text{for all } u,v\in V.
\]
If $T$ is an $\mathcal O$-operator, then $[u,v]_T=T(u)\triangleright v-T(v)\triangleright u$ is a Lie bracket on $V$ \cite[Proposition~2.18]{Kupershmidt}.\\
If $\fh$ is a Lie algebra and $(\fh,\triangleright)$ is a left $\fg$-Lie module such that $\fg$ acts on $\fh$ by derivations, a \emph{relative Rota--Baxter operator of weight $\lambda\in\kk$} \cite[Definition~2.10(v)]{BGN} is a linear map $T\colon\fh\to\fg$ such that
\[
[T(u),T(v)]=T\big(T(u)\triangleright v-T(v)\triangleright u+\lambda[u,v]\big)\qquad\text{for all } u,v\in\fh.
\]
For $\fh=\fg$ with the adjoint action $a\triangleright b=[a,b]$, a relative Rota--Baxter operator of weight $\lambda$ is a \emph{Rota--Baxter operator of weight $\lambda$} on $\fg$ \cite[Definition~2.10(vi)]{BGN}, i.e.\ a linear map $T\colon\fg\to\fg$ such that
\[
[T(u),T(v)]=T\big([T(u),v]+[u,T(v)]+\lambda[u,v]\big)\qquad\text{for all } u,v\in\fg .
\]
In the sequel, we use Sweedler's notation for comultiplication, $\Delta(x)=x_{(1)}\otimes x_{(2)}$, with the summation sign suppressed. A \emph{matched pair of Hopf algebras} \cite[\S1]{AM13}, \cite[Definition~7.2.1]{SM} is a quadruple $(A, H,
\triangleright,\triangleleft)$ consisting of two Hopf algebras $A$ and $H$ such that $(H, \triangleleft)$ is a right $A$-module coalgebra, $(A, \triangleright)$ is a left
$H$-module coalgebra and the following conditions are fulfilled for all $a$, $b\in A$, $g$, $h\in H$
\begin{align}
&h\triangleright1_A=\varepsilon_H(h)1_A,\,\,\,\, 1_H\triangleleft a=\varepsilon_A(a)1_H, \label{mp0} \\
&g \triangleright(ab) = (g_{(1)} \triangleright a_{(1)}) \big( (g_{(2)}\triangleleft a_{(2)})\triangleright b \big),\label{mp2} \\
&(g h) \triangleleft a = \big( g \triangleleft (h_{(1)} \triangleright a_{(1)}) \big)(h_{(2)} \triangleleft a_{(2)}),\label{mp3} \\
&g_{(1)} \triangleleft a_{(1)} \otimes g_{(2)} \triangleright a_{(2)} = g_{(2)}\triangleleft a_{(2)} \otimes g_{(1)} \triangleright a_{(1)}.\label{mp4}
\end{align}
Let $A\subseteq E$ be a Hopf subalgebra. Following \cite[\S 1]{AM13}, a Hopf subalgebra $H\subseteq E$ is an \emph{$A$-complement} of $E$ if the multiplication $\mu\colon A\otimes H\to E$ is bijective.

\subsection{Formal vector fields}\label{sec:Wn}
Let $R=\kk[[t_1,\dots,t_n]]$ denote the ring of formal power series, i.e. formal sums $f=\sum_{\nu\in\NN^n}a_\nu t^\nu$ with $a_\nu\in \kk$ (equivalently,
functions $\NN^n\to \kk$ assigning $\nu\mapsto a_\nu$); we write $f(0)=a_0$ for the constant term of $f$.  We denote by $\fm= (t_{1}, t_{2}, \dots, t_{n})$ the ideal of $R$ generated by $t_1,\dots,t_n$,
and for $d\in\NN$ we consider $R_{\ge d}$ to be the ideal of series without terms of degree $<d$. We recall for further use that $R_{\ge d}=\fm^{d}$ for all $d\in\NN$, as it can be deduced from \cite[Ch.~IV, \S4, no.~6, Proposition~8, p.~A.IV.33]{BourbakiAlg} or \cite[Theorem~8.11]{Matsumura}. For $f\in\mathfrak m$ we write $e^{f}=\sum_{b\ge0}f^b/b!$ which is a well-defined element of $R$, since $f^b\in\mathfrak m^b=R_{\ge b}$, and therefore only finitely many terms contribute to each coefficient.

For $f=\sum_\nu a_\nu t^\nu\in R$ and $i\in\{1,\dots,n\}$ let
$\partial_if\in R$ be the series whose coefficient at $t^\nu$ is
\[
(\partial_if)_\nu:=(\nu_i+1)\,a_{\nu+\varepsilon_i},
\qquad\text{i.e.}\qquad
\partial_i\Bigl(\sum_\nu a_\nu t^\nu\Bigr)=\sum_{\nu:\ \nu_i\ge1}\nu_i\,a_\nu\,t^{\nu-\varepsilon_i}.
\]
It can be easily seen that each $\partial_i$ is a $\kk$-linear derivation of $R$, and
$\partial_i(t_j)=\delta_{ij}$ for all $i,j$. For $\alpha\in\NN^n$ we write $\partial^\alpha=\partial_1^{\alpha_1}\cdots\partial_n^{\alpha_n}$; note that $(\partial^\alpha f)(0)=\alpha!\,a_\alpha$ for $f=\sum_\nu a_\nu t^\nu$.

For a $\kk$-algebra map $\varphi\colon R\to R$ we denote by $J(\varphi)\in M_n(\kk)$ the matrix whose entry $J(\varphi)_{ql}$ is the coefficient of $t_l$ in $\varphi(t_q)$. Since $f\mapsto\varphi(f)(0)$ is a $\kk$-algebra map $R\to\kk$, Lemma~\ref{lem:der}(2) below gives $\varphi(f)(0)=f(0)$ for all $f\in R$, which implies $\varphi(\fm)\subseteq\fm$ and therefore $\varphi(\fm^{2})\subseteq\fm^{2}$. In particular $\varphi(t_q)$ has no constant term, and since $\fm^{2}=R_{\ge2}$ we have $\varphi(t_q)\equiv\sum_{l=1}^nJ(\varphi)_{ql}t_l\pmod{\fm^{2}}$. If $\chi\colon R\to R$ is another $\kk$-algebra map, then
\[
(\varphi\chi)(t_q)=\varphi(\chi(t_q))\equiv\sum_{l=1}^nJ(\chi)_{ql}\,\varphi(t_l)\equiv\sum_{l,m=1}^nJ(\chi)_{ql}J(\varphi)_{lm}\,t_m\pmod{\fm^{2}},
\]
which shows that $J(\varphi\chi)=J(\chi)J(\varphi)$. Moreover, if $\varphi$ is an automorphism of $R$, since $J(\Id)=I_n$, it follows that $J(\varphi^{-1})=J(\varphi)^{-1}$. In other words, $\varphi\mapsto J(\varphi)$ is an anti-homomorphism of groups $\operatorname{Aut}(R)\to GL_n(\kk)$.

The following lemma is well known.
\begin{lemma}\label{lem:der}
\begin{enumerate}[label=\textup{(\arabic*)}]
\item Every $\kk$-linear derivation $D$ of $R$ is of the form $D=\sum_{i=1}^nD(t_i)\,\partial_i$. Hence $W_n:=\Der_\kk(R)$ is a free $R$-module with basis $\partial_1,\dots,\partial_n$, and for $a=\sum_{i=1}^na_i\partial_i$, $b=\sum_{j=1}^nb_j\partial_j$,
\begin{equation}\label{eq:bracket}
[a,b]=\sum_{j=1}^n\sum_{i=1}^n\big(a_i\,\partial_ib_j-b_i\,\partial_ia_j\big)\partial_j .
\end{equation}
\item The only $\kk$-algebra map $R\to\kk$ is $f\mapsto f(0)$.
\item Let $\varphi\colon R\to R$ be a $\kk$-algebra map. Then $\varphi(f)=f(\varphi(t_1),\dots,\varphi(t_n))$ for all $f\in R$, and $\varphi$ is bijective if and only if $J(\varphi)$ is invertible.
\end{enumerate}
\end{lemma}

\begin{proof}
(1) Every derivation of $R$ is continuous \cite[Ch.~IV, \S4, no.~6, Proposition~8(i), p. A.IV.33]{BourbakiAlg}, and a continuous derivation $D$ satisfies $D=\sum_{i=1}^nD(t_i)\,\partial_i$ \cite[Ch.~IV, \S4, no.~6, Proposition~8(iii), pp.~A.IV.33--34]{BourbakiAlg}. Formula \eqref{eq:bracket} follows by evaluating $[a,b]$ on the $t_j$.

(2) $R$ is a local ring with maximal ideal $\fm$ \cite[\S1, Example~1, p.~4]{Matsumura}. The kernel of a $\kk$-algebra map $\chi\colon R\to\kk$ is a maximal ideal, hence equal to $\fm$, and $\chi(f)=\chi\big(f(0)\big)+\chi\big(f-f(0)\big)=f(0)$ since $f-f(0)\in\fm$.

(3) Since $\varphi(\fm)\subseteq\fm$ (see the discussion before the lemma), we have $\varphi(\mathfrak m^k)\subseteq\mathfrak m^k$ for all $k\in\NN$, so $\varphi$ is continuous. By \cite[Ch.~IV, \S4, no.~7, p.~A.IV.36, paragraph following the proof of Lemma~2]{BourbakiAlg}, $\varphi(g)=g(f)$ for all $g\in R$, where $f=(\varphi(t_1),\dots,\varphi(t_n))$, and $\varphi$ is bijective if and only if $f$ is invertible for composition, i.e.\ by \cite[Ch.~IV, \S4, no.~7, Proposition~10, p. A.IV.37]{BourbakiAlg}, if and only if $J(\varphi)$ is invertible.
\end{proof}
By Lemma~\ref{lem:der}(1), every $a\in W_n$ can be written uniquely as $a=\sum_{j=1}^na_j\partial_j$, with coefficients $a_j=a(t_j)\in R$. We denote by $a_j(0)\in\kk$ the constant term of the power series $a_j$, and by $a(0)=\sum_{j=1}^na_j(0)\partial_j$ the \emph{value of $a$ at the origin}.

For $d\ge-1$, let $W_n^{(d)}$ be the space of vector
fields whose coefficients are homogeneous polynomials
of degree $d+1$, and set $W_n^{(d)}=0$ for $d<-1$. Then
\begin{equation}\label{eq:grading}
W_n=\prod_{d\ge-1}W_n^{(d)},\qquad [W_n^{(d)},W_n^{(e)}]\subseteq W_n^{(d+e)},
\end{equation}
i.e.\ every $a\in W_n$ can be written uniquely as $a=\sum_{d\ge-1}a^{(d)}$ with $a^{(d)}\in W_n^{(d)}$, where $a^{(d)}$ collects the terms of degree $d+1$ of the coefficients of $a$ and the sum converges in the $\mathfrak m$-adic topology. If $a(0)=0$, the component $a^{(0)}=\sum_{i,j=1}^n(\partial_ia_j)(0)\,t_i\,\partial_j$ is called the \emph{linear part} of $a$; it is the linearization of the vector field $a$ at the origin. 
In particular, $W_n^{(-1)}=\operatorname{span}_\kk\{\partial_1,\dots,\partial_n\}$ consists of the constant vector fields and $W_n^{(0)}=\operatorname{span}_\kk\{t_i\partial_j\}$ of the linear ones. The grading \eqref{eq:grading} is the standard grading of $W_n$: in the notation of \cite{Fuks}, $W_n^{(d)}$ is the space $W_n(d)$ of \cite[Ch.~1, \S3, no.~7, Example~2${}^\circ$, pp.~29--30]{Fuks}. The \emph{Lie algebra of affine vector fields} is $\mathfrak{aff}_n=W_n^{(-1)}\oplus W_n^{(0)}\cong\kk^n\rtimes\mathfrak{gl}_n(\kk)$ (see Lemma~\ref{lem:VA}), the Lie algebra of the affine group $\kk^n\rtimes GL_n(\kk)$. A word of caution regarding terminology is necessary: the Lie algebras introduced above should not be confused with the affine Kac--Moody algebras, which are often called affine Lie algebras.

\section{The universal factorization}\label{sec:proofA}

In this section we introduce the factorization $W_n=L_0\oplus\fh_0$, compute its canonical matched pair and describe its deformation maps in coordinates. The main result of this section is Theorem~A, which is proved below as Theorem~\ref{thm:A}.

To this end, let
\[
L_0=\Big\{\sum_{j=1}^na_j\partial_j:\ a_j\in\mathfrak m\Big\},\qquad \fh_0=\operatorname{span}_\kk\{\partial_1,\dots,\partial_n\}.
\]
$L_0$ is a Lie subalgebra of $W_n$ by \eqref{eq:bracket}: indeed, if all $a_i,b_i\in\mathfrak m$, then all coefficients $\sum_{i=1}^n(a_i\,\partial_ib_j-b_i\,\partial_ia_j)$ of $[a,b]$ belong to $\mathfrak m$, as desired. $\fh_0 = W_n^{(-1)}$ is obviously an abelian subalgebra of $W_n$. Moreover, every $a\in W_n$ decomposes as
\[
a=\big(a-a(0)\big)+a(0),\quad {\rm with} \quad a-a(0)=\sum_{j=1}^n\big(a_j-a_j(0)\big)\partial_j\in L_0,\quad a(0)=\sum_{j=1}^na_j(0)\partial_j\in\fh_0,
\]
since each $a_j-a_j(0)$ has zero constant term (i.e.\ belongs to $\mathfrak m$), while $a(0)$ has constant coefficients. Hence $W_n=L_0+\fh_0$, and the sum is direct because an element $\sum_{j=1}^n\lambda_j\partial_j$ which belongs to $\fh_0\cap L_0$ has $\lambda_j\in\kk\cap\mathfrak m= \{0\}$. Thus $W_n=L_0\oplus\fh_0$ and $\fh_0$ is an $L_0$-complement of $W_n$.\\
In terms of the grading \eqref{eq:grading}, we have $\fh_0=W_n^{(-1)}$ and $L_0=\prod_{d\ge0}W_n^{(d)}$, and $L_0$ is the term $L_0(n)$ of the filtration of \cite[Ch.~1, \S1, no.~3, pp.~4--5]{Fuks}. In particular, the linear part $a^{(0)}$ is defined for every $a\in L_0$, and $\mathfrak{aff}_n=\fh_0\oplus W_n^{(0)}$.

\begin{lemma}\label{lem:ev0}
Let $\mathrm{ev}_0\colon W_n\to\fh_0$ be the $\kk$-linear map defined by 
\[
\mathrm{ev}_0(a)=a(0)=\sum_{i=1}^na_i(0)\partial_i, \qquad a=\sum_{i=1}^na_i\partial_i .
\]
Then $\ker\mathrm{ev}_0=L_0$ and $\mathrm{ev}_0|_{\fh_{0}} = \Id$. Moreover, for every $L_0$-complement $\fk$ of $W_n$ the restriction $\mathrm{ev}_0|_{\fk}\colon\fk\to\fh_0$ is a linear isomorphism. In particular, for every $v\in\fh_0$ there is a unique element of $\fk$ whose value at $0$ is $v$.
\end{lemma}
\begin{proof}
Let $a=\sum_{i=1}^{n} a_i\partial_i \in W_n$. By the definition of $L_0$ we have $a\in L_0$ if and only if all $a_i\in\fm$. Since $\fm$ consists of the series with zero constant term, $a\in L_0$ if and only if $a_i(0)=0$ for all $i \in\{1,\dots,n\}$, i.e.\ $\mathrm{ev}_0(a)=0$. Therefore $\ker\mathrm{ev}_0=L_0$. On the other hand, the elements of $\fh_0$ have constant coefficients, which leads to $\mathrm{ev}_0(v)=v$ for all $v\in\fh_0$. 

Now let $\fk$ be an $L_0$-complement of $W_n$. The kernel of $\mathrm{ev}_0|_{\fk}$ is $\fk\cap L_0= \{0\}$, proving that $\mathrm{ev}_0|_{\fk}$ is injective. For surjectivity, let $v\in\fh_0$; since $W_n=L_0+\fk$, we can write $v=a+z$ with $a\in L_0$ and $z\in\fk$. We obtain $\mathrm{ev}_0(z)=\mathrm{ev}_0(v)-\mathrm{ev}_0(a)=v$, as desired.
\end{proof}

\begin{remark}\label{rem:CM}
The above factorization $W_n=L_0\oplus\fh_0$ is the formal, infinitesimal analogue of the exact group factorization 
\[
\mathrm{Diff}(\mathbb R^n)=T\cdot\mathrm{Diff}_0(\mathbb R^n),\qquad \varphi=\tau_{\varphi(0)}\circ(\tau_{-\varphi(0)}\circ\varphi),
\]
where $\mathrm{Diff}(\mathbb R^n)$ denotes the group of $C^\infty$-diffeomorphisms of $\mathbb R^n$, while $T$ and $\mathrm{Diff}_0(\mathbb R^n)$ denote its subgroups of translations and of diffeomorphisms fixing the origin, respectively. Since $\mathrm{Diff}(\mathbb R^n)$ acts transitively on $\mathbb R^n$, $T$ acts regularly on $\mathbb R^n$, and $\mathrm{Diff}_0(\mathbb R^n)$ is the stabilizer of $0$, this factorization is a special case of \cite[\S3.5, p.~91, first paragraph]{DM}.\\
Another possible factorization of $W_n$ into two Lie subalgebras is 
\[
W_n=\mathfrak{aff}_n\oplus L_1, \qquad L_1=\prod_{d\ge1}W_n^{(d)}.
\]
This is the formal, infinitesimal analogue of the exact group factorization 
\[
\mathrm{Diff}(\mathbb R^n)=G\cdot N, \qquad G=\mathbb R^n\rtimes GL(n,\mathbb R), \qquad N=\{\psi\in\mathrm{Diff}(\mathbb R^n):\psi(0)=0,\ \psi'(0)=\Id\},
\]
where $G$ is the group of affine transformations of $\mathbb R^n$, whose Lie algebra is $\mathfrak{aff}_n$ \cite[\S1.1, pp.~712--713]{MR}, and $N$ is the group of diffeomorphisms tangent to the identity at $0$ \cite[Proposition~2.1, p.~740]{MR}.
\end{remark}
We start by computing the canonical matched pair of the factorization $W_n=L_0\oplus\fh_0$ introduced above.

\begin{proposition}\label{prop:actions}
The actions \eqref{eq:actions} of the factorization $W_n=L_0\oplus\fh_0$ are given for all $x=\sum_{i=1}^nv_i\partial_i\in\fh_0$ and $a=\sum_{j=1}^na_j\partial_j\in L_0$ as follows:
\begin{equation}\label{eq:matchpair}
x\lt a=\sum_{j=1}^nx(a_j)(0)\,\partial_j,\qquad x\rt a=\sum_{j=1}^n\big(x(a_j)-x(a_j)(0)\big)\partial_j .
\end{equation}
\end{proposition}

\begin{proof}
To start with, having in mind that the coefficients of $x$ are in the base field $\kk$, a straightforward computation based on \eqref{eq:bracket} shows that we have:
\[
[x, a] = \sum_{j=1}^nx(a_j)\partial_j.
\]
We can now write
\[
[x, a] = \sum_{j=1}^n(x(a_j) - x(a_j)(0))\partial_j + \sum_{j=1}^nx(a_j)(0)\partial_j \in L_0 + \fh_0,
\]
and the desired conclusion now follows.
\end{proof}
Next we look at deformation maps for the canonical matched pair described in Proposition~\ref{prop:actions}. A $\kk$-linear map $r:\fh_0\to L_0$ is uniquely determined by an $n$-tuple $X_i=r(\partial_i)=\sum_{q=1}^nX_i^q\partial_q\in L_0$ where $X_i^q \in \fm$ for all $i$, $q \in \{1,\dots,n\}$. We denote
\[
Y_i=f_r(\partial_i)=\partial_i+X_i,\qquad c_{ij}^q(r)=\big(\partial_iX_j^q-\partial_jX_i^q\big)(0).
\]
Since $X_i\in L_0=\ker\mathrm{ev}_0$ by Lemma~\ref{lem:ev0}, we have
\begin{equation}\label{eq:Yval}
\mathrm{ev}_0(Y_i)=Y_i(0)=\partial_i\quad {\rm for\,\, all}\,\,\,\, i \in\{1,\dots,n\}.
\end{equation}
If $r$ is a deformation map, it follows by Theorem~\ref{thm:AM}(1) that $f_r$ is a linear bijection from $\fh_0$ onto the $L_0$-complement $\widetilde{(\fh_0)}_r$ and $\{Y_1,\dots,Y_n\}$ is a basis of $\widetilde{(\fh_0)}_r$.

\begin{proposition}\label{prop:DMcoord}
Let $r:\fh_0\to L_0$ be a $\kk$-linear map. Then:
\begin{enumerate}[label=\textup{(\arabic*)}]
\item $[\partial_i,\partial_j]_r=\sum_{q=1}^nc_{ij}^q(r)\,\partial_q$.
\item The following are equivalent:
\begin{enumerate}[label=\textup{(\alph*)}]
\item $r$ is a deformation map;
\item $\operatorname{span}_\kk\{Y_1,\dots,Y_n\}$ is a Lie subalgebra of $W_n$;
\item $[Y_i,Y_j]=\sum_{l=1}^nc_{ij}^l(r)\,Y_l$ for all $i,j \in\{1,\dots,n\}$;
\item for all $i,j,q\in\{1,\dots,n\}$,
\[
(\partial_i+X_i)(X_j^q)-(\partial_j+X_j)(X_i^q)=c_{ij}^q(r)+\sum_{l=1}^nc_{ij}^l(r)\,X_l^q .
\]
\end{enumerate}
\end{enumerate}
\end{proposition}

\begin{proof}
(1) As $\fh_0$ is abelian, \eqref{eq:defmap} gives $[\partial_i,\partial_j]_r=\partial_i\lt X_j-\partial_j\lt X_i$. Applying Proposition~\ref{prop:actions} yields:
\[
[\partial_i,\partial_j]_r=\partial_i\lt X_j-\partial_j\lt X_i = \sum_{q=1}^n (\partial_iX_j^q)(0) \partial_{q} - \sum_{q=1}^n (\partial_jX_i^q)(0) \partial_{q} = \sum_{q=1}^n c_{ij}^{q}(r) \partial_{q}.
\]
(2) (a)$\Leftrightarrow$(b): By Theorem~\ref{thm:AM}(1), $r$ is a deformation map if and only if $\widetilde{(\fh_{0})}_r$ is a Lie subalgebra of $W_n$. Since $\partial_1,\dots,\partial_n$ is a basis of $\fh_0$ and $f_r$ is $\kk$-linear, 
\[
\widetilde{(\fh_{0})}_r=f_r(\fh_0)=\operatorname{span}_\kk\{f_r(\partial_1),\dots,f_r(\partial_n)\}=\operatorname{span}_\kk\{Y_1,\dots,Y_n\}.
\]
This shows that $\widetilde{(\fh_{0})}_r$ being a Lie subalgebra of $W_n$ is equivalent to $\operatorname{span}_\kk\{Y_1,\dots,Y_n\}$ being a Lie subalgebra of $W_n$, as desired.

(a)$\Rightarrow$(c): If $r$ is a deformation map, then by Theorem~\ref{thm:AM}(1) the map $f_r\colon(\fh_0,[\cdot,\cdot]_r)\to \widetilde{(\fh_{0})}_r$ is an isomorphism of Lie algebras. Hence, using (1),
\[
[Y_i,Y_j]=[f_r(\partial_i),f_r(\partial_j)]=f_r\big([\partial_i,\partial_j]_r\big)=f_r\Big(\sum_{q=1}^nc_{ij}^q(r)\,\partial_q\Big)=\sum_{q=1}^nc_{ij}^q(r)\,Y_q .
\]

(c)$\Rightarrow$(b): By (c), the bracket of any two of the vectors $Y_1,\dots,Y_n$ lies in $\operatorname{span}_\kk\{Y_1,\dots,Y_n\}$ and therefore $\operatorname{span}_\kk\{Y_1,\dots,Y_n\}$ is a subalgebra of $W_n$.

Thus (a), (b) and (c) are equivalent.

(c)$\Leftrightarrow$(d): By Lemma~\ref{lem:der}(1), every $a\in W_n$ satisfies $a=\sum_{q=1}^na(t_q)\,\partial_q$, so two elements of $W_n$ are equal if and only if they take the same values on $t_1,\dots,t_n$. We compute both sides of (c) on $t_q$. Recall first that we have $\partial_l(t_q)=\delta_{lq}$ and $X_l(t_q)=X_l^q$, so
\[
Y_l(t_q)=\delta_{lq}+X_l^q .
\]
Now the right-hand side of (c), evaluated at $t_q$, is
\[
\Big(\sum_{l=1}^nc_{ij}^l(r)\,Y_l\Big)(t_q)=\sum_{l=1}^nc_{ij}^l(r)\big(\delta_{lq}+X_l^q\big)=c_{ij}^q(r)+\sum_{l=1}^nc_{ij}^l(r)\,X_l^q ,
\]
which is the right-hand side of (d). On the other hand, since the bracket of $W_n$ is the commutator of derivations and derivations vanish on constants,
\[
[Y_i,Y_j](t_q)=Y_i\big(Y_j(t_q)\big)-Y_j\big(Y_i(t_q)\big)=Y_i(X_j^q)-Y_j(X_i^q)=(\partial_i+X_i)(X_j^q)-(\partial_j+X_j)(X_i^q),
\]
which is the left-hand side of (d). Hence, for fixed $i,j$, the identity in (c) holds if and only if (d) holds for all $q$. The proof is now finished.
\end{proof}

We continue our analogy with group theory by revisiting the Lie algebra counterpart of Cayley's embedding, which is based on the fact that every Lie algebra acts by derivations on the dual of its enveloping algebra. In order to make the statement precise, we need to recall some classical material. Throughout, we assume $\fh$ to be a finite-dimensional Lie algebra with $\kk$-basis $\{e_{1}, \dots, e_{n}\}$ and write $U = U(\fh)$ for its enveloping algebra. Furthermore, let $U^*=\operatorname{Hom}_\kk(U,\kk)$ be the dual algebra of (the underlying coalgebra of) $U$, endowed with the convolution product and unit given as follows
\[
(f \ast g) (u) := \sum f(u_{(1)}) \, g(u_{(2)}), \qquad 1_{U^*} := \varepsilon
\]
for all $f$, $g\in U^*$ and $u\in U$. As proved in \cite[Lemma~5.5.4]{Montgomery} (see also \cite[Ch.~II, \S1, no.~5, Proposition~10, p.~119]{Bourbaki} or the case $\fg_0=0$ of \cite[first Corollary, p. 466]{Blattner69}), we have an isomorphism of algebras $\Phi:U^*\to R$ given by
\begin{equation}\label{eq:Phi}
\Phi(f)=\sum_\alpha f(E^{(\alpha)})\,t^\alpha .
\end{equation}
Under the above isomorphism, $t_i$ corresponds to the functional $\xi_i\in U^*$ which gives the coefficient of $e_i$ in the PBW expansion: if $u=\sum_\alpha c_\alpha e^\alpha$, then 
\[
\xi_i(u)=c_{\varepsilon_i}.
\]
In other words, we have 
\[
\xi_i(e^\alpha)=\delta_{\alpha,\varepsilon_i}, \quad {\rm for\,\, all}\,\, \alpha\in\NN^n .
\]
In particular
\[
\xi_i(e_j)=\xi_i(e^{\varepsilon_j})=\delta_{\varepsilon_j,\varepsilon_i}=\delta_{ij}, \quad {\rm for\,\, all}\,\, i, j \in\{1,\dots,n\} .
\]
Moreover, since $E^{(0)}=1$, $\varepsilon_i!=1$ and $E^{(\varepsilon_i)}=e_i$, \eqref{eq:Phi} shows that for every $f\in U^*$ we have
\begin{equation}\label{eq:Phicoef}
\Phi(f)(0)=f(1),\quad {\rm and\,\, the\,\, coefficient\,\, of\,\,} t_i \,\,{\rm in}\,\,\Phi(f)\,\, {\rm is}\,\,f(e_i).
\end{equation}
Furthermore, for each $u \in U$, we define the right translation map $D_{u}: U^* \to U^*$ by 
\begin{equation}\label{eq:rtra}
D_{u}(f)(v) = f(vu) \,\, {\rm for\,\, all} \,\,f \in U^*\,\, {\rm and}\,\, v \in U.
\end{equation}
The operators $D_u$ above are the right translations that endow the dual $U^*$ of the bialgebra $U$ with a $U$-module algebra structure. More precisely,  the action $u \rightharpoonup f = D_{u}(f)$, given by $D_{u}(f)(v)=f(vu)$ is the action considered in \cite[Example~1.6.6]{Montgomery}, which makes $U^*$ a $U$-module algebra by \cite[Example~4.1.10]{Montgomery}.\\ 
It can be easily seen that $D_{x}$ is a derivation of $U^*$ for each $x \in \fh$: indeed, $\Delta(vx)=\sum v_{(1)}x\otimes v_{(2)}+v_{(1)}\otimes v_{(2)}x$ for primitive $x$, and applying $f\otimes g$ yields the Leibniz rule for $D_x$. Moreover, $D_u\circ D_v=D_{uv}$ for all $u,v\in U$ which implies 
\[
[D_x,D_y]=D_{[x,y]}, \quad {\rm for\,\, all} \,\, x, y \in \fh.
\]
Therefore, we have a Lie algebra homomorphism $\fh \to {\rm Der}_{\kk}(U^*)$ which sends each $x \in \fh$ to $D_{x}$. Thus, using the algebra isomorphism $\Phi:U^*\to R$, we can now define a Lie algebra homomorphism $\rho: \fh \to W_{n}$ by 
\[
\rho(x)=\Phi\circ D_x\circ\Phi^{-1},\quad {\rm for\,\, all}\,\, x \in \fh .
\]
Note that this is precisely the case $\fg_0=0$ of Blattner's version \cite[\S4, Theorem~1, p. 463]{Blattner69} of the realization theorem of Guillemin and Sternberg \cite[\S6, Theorem~III, p.~33]{GS}. Explicitly,
\begin{equation}\label{eq:rho}
\rho(e_j)=\sum_{i=1}^n\Big(\sum_{\alpha}\xi_i\big(E^{(\alpha)}e_j\big)\,t^\alpha\Big)\partial_i .
\end{equation}
We call $\rho$ the \emph{formal vector field realization of $\fh$}. We are now in a position to prove the main result of this section:
\begin{theorem}[Theorem~A]\label{thm:A}
Let $(L_0,\fh_0,\rt,\lt)$ be the canonical matched pair of the factorization $W_n=L_0\oplus\fh_0$.
\begin{enumerate}[label=\textup{(\arabic*)}]
\item A Lie algebra is isomorphic to an $L_0$-complement of $W_n$ if and only if it is $n$-dimensional.
\item Every $n$-dimensional Lie algebra is isomorphic to $(\fh_0)_r$ for a deformation map $r:\fh_0\to L_0$. Writing $r(\partial_i)=\sum_{q=1}^nX_i^q\partial_q$, the deformed Lie bracket is given by
\[
[\partial_i,\partial_j]_r=\sum_{q=1}^n\big(\partial_iX_j^q-\partial_jX_i^q\big)(0)\,\partial_q .
\]
\item The factorization index $[W_n:L_0]^f$ equals the number of isomorphism types of $n$-dimensional Lie algebras over $\kk$.
\end{enumerate}
\end{theorem}

\begin{proof}
(1) Let $\fh$ be an $n$-dimensional Lie algebra with $\kk$-basis $\{e_{1}, \dots, e_{n}\}$ and consider its formal vector field realization given by the Lie algebra homomorphism $\rho:\fh \to W_n$. By denoting $Y_{i} = \rho(e_{i})$ for all $i \in\{1,\dots,n\}$ it follows that $\rho(\fh)=\operatorname{span}_\kk\{Y_1,\dots,Y_n\}$ is a Lie subalgebra of $W_n$. In order to prove that $\rho(\fh)$ and $L_0$ intersect trivially we use the map $\mathrm{ev}_0\colon W_n\to\fh_0$ of Lemma~\ref{lem:ev0}, whose kernel is $L_0$.
Now \eqref{eq:rho} together with Lemma~\ref{lem:der} gives
\[
Y_j(t_i)= \rho(e_{j})(t_{i}) =\sum_\alpha\xi_i\big(E^{(\alpha)}e_j\big)\,t^\alpha ,
\]
where $\xi_i$ is the functional satisfying $\Phi^{-1}(t_i)=\xi_i$ for all $i \in \{1,\dots,n\}$ (see the discussion before the theorem). This series is $\Phi(D_{e_j}\xi_i)$, so by \eqref{eq:Phicoef} its constant term is $(D_{e_j}\xi_i)(1)=\xi_i(e_j)=\delta_{ij}$. In other words we have $Y_j(t_i)(0) = \delta_{ij}$. Now by Lemma~\ref{lem:der}(1) we have $Y_j=\sum_iY_j(t_i)\,\partial_i$ and by the definition of $\mathrm{ev}_0$ we obtain
\begin{equation}\label{eq:ev0}
\mathrm{ev}_{0}(Y_{j}) = \sum_iY_j(t_i)(0)\,\partial_i =\sum_{i=1}^n\delta_{ij}\,\partial_i=\partial_j\quad {\rm for \,\, all}\,\,\, j \in\{1,\dots,n\}.
\end{equation}
Furthermore, given $\lambda_1,\dots,\lambda_n\in\kk$, by the linearity of $\mathrm{ev}_0$ and the formula above we arrive at
\[
\mathrm{ev}_0\Big(\sum_{j=1}^n\lambda_jY_j\Big)=\sum_{j=1}^n\lambda_j\,\mathrm{ev}_0(Y_j)=\sum_{j=1}^n\lambda_j\,\partial_j .
\]
Suppose that $\sum_{j=1}^{n}\lambda_jY_j\in L_0$. Since $L_0=\ker\mathrm{ev}_0$, the above formula comes down to $\sum_{j=1}^n\lambda_j\,\partial_j =0$. As proved in Lemma~\ref{lem:der}(1), the vector fields $\partial_1,\dots,\partial_n$ form a basis of the $R$-module $W_n$. Therefore, they are linearly independent over $\kk$ which leads to $\lambda_1=\dots=\lambda_n=0$. Now since any element of $\rho(\fh)\cap L_0$ has the form $\sum_{j=1}^{n}\lambda_jY_j$ and must lie in $L_{0}$, the previous discussion implies $\rho(\fh)\cap L_0=\{0\}$. The same computation above, applied to $\sum_{j=1}^{n}\mu_jY_j=0\in L_0$, shows that $Y_1,\dots,Y_n$ are linearly independent. This proves that $\rho$ is injective and therefore $\rho(\fh)$ and $\fh$ are isomorphic Lie algebras.

Consider now $a=\sum_{j=1}^{n}a_j\partial_j\in W_n$ and let $b=\sum_{j=1}^{n}a_j(0)\,Y_j\in\rho(\fh)$. Our previous computation yields:
\[
\mathrm{ev}_0(a-b)=\mathrm{ev}_0(a)-\mathrm{ev}_0(b)=\sum_{j=1}^{n}a_j(0)\,\partial_j-\sum_{j=1}^{n}a_j(0)\,\partial_j=0 ,
\]
so $a-b\in\ker\mathrm{ev}_0=L_0$. Hence $a=(a-b)+b\in L_0+\rho(\fh)$ which shows that $W_n = L_{0} + \rho(\fh)$. Together with $\rho(\fh)\cap L_0=0$ this gives $W_n=L_0\oplus\rho(\fh)$, so $\rho(\fh)$ is an $L_0$-complement of $W_n$, isomorphic to $\fh$.

Conversely, by Lemma~\ref{lem:ev0}, any $L_0$-complement $\fh'$ is isomorphic as a vector space to $\fh_0$, via $\mathrm{ev}_0$, and therefore has dimension $n$. In particular, a Lie algebra isomorphic to an $L_0$-complement of $W_n$ has dimension $n$, and conversely every $n$-dimensional Lie algebra $\fh$ is isomorphic to the $L_0$-complement $\rho(\fh)$.

(2) Let $\fh$ be an $n$-dimensional Lie algebra with basis $e_1,\dots,e_n$, let $\fh'=\rho(\fh)$ and $Y_j=\rho(e_j) \in \fh'$, as in (1). In particular, we already proved in (1) that $\fh'$ is an $L_0$-complement of $W_n$. By Theorem~\ref{thm:AM}(2), we have a unique deformation map $r\colon\fh_0\to L_0$ such that
\[
\fh'=\widetilde{(\fh_{0})}_r=\{x+r(x) ~|~ x\in\fh_0\}.
\]
We can in fact determine explicitly this deformation map $r$. By \eqref{eq:ev0}, for $Y_j\in\fh'$ we have $\mathrm{ev}_0(Y_j)=\partial_j$. On the other hand, for $\partial_j+r(\partial_j)\in \widetilde{(\fh_{0})}_r=\fh'$ we also have $\mathrm{ev}_0(\partial_j+r(\partial_j))=\partial_j$ by \eqref{eq:Yval}. As $\fh'$ is an $L_0$-complement of $W_n$ by (1), Lemma~\ref{lem:ev0} shows that these two elements of $\fh'$ coincide. Putting everything together, we proved that for all $j \in\{1,\dots,n\}$
\begin{equation}\label{eq:defr}
r(\partial_j)=Y_j-\partial_j.
\end{equation}
Applying Theorem~\ref{thm:AM}(1), the map $f_r\colon(\fh_0,[-,-]_r)\to \widetilde{(\fh_{0})}_r=\fh'$, $x\mapsto x+r(x)$, is an isomorphism of Lie algebras. Moreover, using (\ref{eq:defr}) yields
\[
f_r(\partial_j)=\partial_j+r(\partial_j)=Y_j=\rho(e_j).
\]
We can now conclude that the following composition is an isomorphism of Lie algebras
\[
\fh\xrightarrow{\ \ \rho\ \ }\fh'\xrightarrow{\ \ f_r^{-1}\ \ }(\fh_0)_r, \quad \psi = f_r^{-1} \circ \rho: \fh \to (\fh_0)_r,
\]
given explicitly by $\psi(e_j)=f_r^{-1}(\rho(e_j))=f_r^{-1}(f_r(\partial_j))=\partial_j$ for all $j \in\{1,\dots,n\}$. \\
We are left to prove the formula for the deformed bracket. Writing $r(\partial_i)=X_i=\sum_{q=1}^nX_i^q\partial_q$ and applying Proposition~\ref{prop:DMcoord}(1) gives $[\partial_i,\partial_j]_r=\sum_{q=1}^nc_{ij}^q(r)\,\partial_q$, where $c_{ij}^q(r)=\big(\partial_iX_j^q-\partial_jX_i^q\big)(0)$, which is precisely the formula in the statement.

(3) In light of Theorem~\ref{thm:AM}(3), the isomorphism classes of $L_0$-complements of $W_n$ are in bijection with $\HA^2(\fh_0,L_0\mid(\rt,\lt))$, and therefore $[W_n:L_0]^f=|\HA^2(\fh_0,L_0\mid(\rt,\lt))|$ by the very definition of the factorization index. Now by (1) every complement has dimension $n$, and every $n$-dimensional Lie algebra is isomorphic to some complement. Therefore, the isomorphism classes of $L_0$-complements coincide with the isomorphism classes of $n$-dimensional Lie algebras, which finishes the proof.
\end{proof}

It turns out that $L_{0}$-complements of $W_{n}$ can be described in terms of Lie-Rinehart algebras which are known for playing a fundamental role in mathematical physics and quantization, particularly in Poisson geometry. They provide an algebraic framework for encoding observables and symmetries, unifying classical Lie algebras, Lie algebroids, singular foliations, and differential operators.\\ 
Recall that a \emph{Lie--Rinehart algebra} over a commutative $\kk$-algebra $A$ is a Lie algebra $\mathfrak L$ which is also an $A$-module, together with an $A$-linear Lie algebra homomorphism $\rho_{\mathfrak L}\colon\mathfrak L\to\Der_\kk(A)$, called the \emph{anchor}, such that 
\[
[X,aY]=a[X,Y]+\rho_{\mathfrak L}(X)(a)\,Y\quad {\rm for\,\, all}\,\, X,Y \in \mathfrak L\,\, {\rm and}\,\, a\in A
\]
(see \cite[\S2, (2.1), p.~197]{Rinehart}, \cite[\S1, (1.1.a)--(1.1.b), p.~61]{Huebschmann}). Since $R$ is commutative, the $R$-module $W_n=\Der_\kk(R)$, with the identity map as anchor, is a Lie--Rinehart algebra over $R$ (see \cite[\S1, the example following (1.1.a)--(1.1.b), p.~61]{Huebschmann}). If $\fk\subseteq W_n$ is a Lie subalgebra, then $\fk$ acts on $R$ by derivations, and $R\otimes\fk$, with the bracket
\[
[f\otimes Z,g\otimes Z']=fg\otimes[Z,Z']+fZ(g)\otimes Z'-gZ'(f)\otimes Z\quad {\rm for\,\, all} \,\,f,g\in R,\, Z,Z'\in\fk
\]
and the anchor $f\otimes Z\mapsto fZ$, is a Lie--Rinehart algebra over $R$. Indeed, this is precisely the crossed product of \cite[Example~1.16.4, p.~69]{Huebschmann}, whose bracket and anchor are given by \cite[(1.16.1)--(1.16.2), p.~68]{Huebschmann} (see also \cite[Proposition~1.16, p.~68]{Huebschmann} and \cite[(3.5), p.~199]{Rinehart}). We call it the \emph{action Lie--Rinehart algebra of $\fk$}. Its anchor $R\otimes\fk\to W_n$ is a morphism of Lie--Rinehart algebras over $R$.
\begin{proposition}\label{prop:LR}
An $n$-dimensional Lie subalgebra $\fk\subseteq W_n$ is an $L_0$-complement if and only if the anchor $R\otimes\fk\to W_n$ is an isomorphism of Lie--Rinehart algebras. Moreover, for every $n$-dimensional Lie algebra $\fh$, the Lie--Rinehart algebra $(R,W_n)$ is isomorphic to the action Lie--Rinehart algebra $R\otimes\fh$, where $\fh$ acts on $R$ by derivations through the formal vector field realization $\rho$.
\end{proposition}
\begin{proof}
Let $Z_1,\dots,Z_n$ be a basis of $\fk$. The anchor is an $R$-linear map between free $R$-modules of rank $n$, and its matrix with respect to the bases $1\otimes Z_j$ and $\partial_i$ is $\big(Z_j(t_i)\big)_{i,j}\in M_n(R)$. Since $R$ is a local ring, this matrix is invertible if and only if its value at $0$, which is the matrix of $\mathrm{ev}_0|_{\fk}\colon\fk\to\fh_0$, is invertible. If $\fk$ is an $L_0$-complement, $\mathrm{ev}_0|_{\fk}$ is an isomorphism by Lemma~\ref{lem:ev0}. Conversely, if $\mathrm{ev}_0|_{\fk}$ is an isomorphism, then $\fk\cap L_0=\fk\cap\ker\mathrm{ev}_0=0$, and since $\dim\fk=n=\dim W_n/L_0$, the subalgebra $\fk$ is an $L_0$-complement. Thus the $L_0$-complements of $W_n$ are exactly the Lie subalgebras $\fk$ for which $(R,W_n)$ is the action Lie--Rinehart algebra of $\fk$.

Finally, let $\fh$ be an $n$-dimensional Lie algebra. By Theorem~\ref{thm:A}(1) and its proof, $\rho(\fh)$ is an $L_0$-complement of $W_n$ and $\rho\colon\fh\to\rho(\fh)$ is an isomorphism of Lie algebras. Hence $\Id_R\otimes\rho\colon R\otimes\fh\to R\otimes\rho(\fh)$ is an isomorphism of Lie--Rinehart algebras, and the anchor $R\otimes\rho(\fh)\to W_n$ is an isomorphism by the first part of the proposition. The proof is now finished.
\end{proof}

Passing to enveloping algebras, we obtain the answer to the classifying complements problem for the Hopf algebra extension $U(L_0)\subseteq U(W_n)$.

\begin{theorem}[Theorem~B]\label{thm:C}
The $U(L_0)$-complements of the Hopf algebra $U(W_n)$ are exactly the Hopf subalgebras $U(\fh')$ with $\fh'$
an $L_0$-complement of $W_n$. Thus, up to Hopf algebra isomorphism, they are precisely the universal enveloping
algebras of the $n$-dimensional Lie algebras over $\kk$. Each of them is isomorphic as a Hopf algebra to an
$r$-deformation of the polynomial Hopf algebra $U(\fh_0)=\kk[\partial_1,\dots,\partial_n]$, for some deformation map $r\colon U(\fh_0)\to U(L_0)$.
Furthermore, the factorization indices satisfy
\[
[U(W_n):U(L_0)]^f=[W_n:L_0]^f.
\]
\end{theorem}
\begin{proof}
Let $E=U(W_n)$ and $A=U(L_0)$. For a Lie subalgebra $\fh'$ of $W_n$, the canonical homomorphism $U(\fh')\to E$ is injective \cite[Ch.~I, \S2, no.~7, Corollary~5(a), p.~22]{Bourbaki}, and we identify $U(\fh')$ with its image, the subalgebra of $E$ generated by $\fh'$. If $\fh'$ is an $L_0$-complement of $W_n$, then by the PBW theorem \cite[Ch.~I, \S2, no.~7, Corollary~6, p.~22]{Bourbaki} it follows that the multiplication $A\otimes U(\fh')\to E$ is bijective. Moreover, as $U(\fh')$ is generated by primitive elements, it is a Hopf subalgebra of $E$ and therefore an $A$-complement of $E$.

Conversely, let $H$ be an $A$-complement of $E$. As a Hopf subalgebra of the cocommutative connected Hopf algebra $E$ \cite[Proposition~5.5.3, 1)]{Montgomery}, $H$ is cocommutative and connected: indeed, its coradical $H_{0}$ is $H\cap E_0=\kk1$ by \cite[Lemma~5.1.9 and Proposition~5.5.3, 1)]{Montgomery}. It follows by the Cartier--Kostant theorem \cite[Theorem~5.6.5]{Montgomery}, that $H$ is primitively generated, i.e. $H$ is isomorphic to the enveloping algebra $U(\fh')$, where $\fh' = P(H)$. Furthermore, the Hopf algebra isomorphism $\psi\colon U(\fh')\to H$ is precisely the canonical map $\psi\colon U(\fh')\to H$ induced by the inclusion of $\fh'=P(H)$ into $H$ \cite[Theorem~5.18]{MM}; here $\fh'=P(H)\subseteq P(E)=W_n$ by \cite[Proposition~5.5.3, 2)]{Montgomery}, so that $U(\fh')$ is the subalgebra of $E$ generated by $\fh'$, as above. Now consider the tensor product bialgebra $A\otimes H$, seen as a Lie algebra with the commutator bracket, and the $\kk$-linear map $L_0\times\fh'\to A\otimes H$ defined by $(x,y)\mapsto x\otimes1+1\otimes y$. It is a homomorphism of Lie algebras, since the elements $x\otimes1$ and $1\otimes y$ commute in $A\otimes H$. Moreover, as $x\otimes1$ and $1\otimes y$ are primitive elements in $A\otimes H$, the aforementioned map takes values in $P(A\otimes H)$ and by \cite[Ch.~II, \S1, no.~4, Proposition~8, p.~116]{Bourbaki}, it extends to a bialgebra homomorphism $\theta\colon U(L_0\times\fh')\to A\otimes H$. Furthermore, the algebra isomorphism $\tau\colon U(L_0\times\fh')\to U(L_0)\otimes U(\fh')$ constructed in the proof of \cite[Ch.~I, \S2, no.~2, Proposition~2, p.~14]{Bourbaki} is also induced by the Lie algebra homomorphism $(x,y)\mapsto x\otimes1+1\otimes y$. Therefore, since both $\theta$ and $(\Id_A\otimes\psi)\circ\tau$ are unital algebra homomorphisms that agree on $L_0\times\fh'$ we must have $\theta=(\Id_A\otimes\psi)\circ\tau$. In particular, this shows that $\theta$ is a bijective algebra homomorphism and therefore an isomorphism of bialgebras. Hence $\theta$ maps $P(U(L_0\times\fh'))$ onto $P(A\otimes H)$ and by \cite[Proposition~5.5.3, 2)]{Montgomery}, we obtain
\[
P(A\otimes H)=L_0\otimes1\oplus1\otimes\fh' .
\]
The multiplication $\mu\colon A\otimes H\to E$ is the restriction of the multiplication of the bialgebra $E$ and is therefore a coalgebra map. Furthermore, it is bijective because $H$ is an $A$-complement of $E$, hence a coalgebra isomorphism satisfying $\mu(1\otimes1)=1$. Therefore, it maps $P(A\otimes H)$ bijectively onto $P(E)=W_n$, and since $\mu(x\otimes1+1\otimes y)=x+y$ for $x\in L_0$, $y\in\fh'$, we get
\[
W_n=L_0\oplus\fh' .
\]
As $\fh'=P(H)$ is a Lie subalgebra, it is an $L_0$-complement of $W_n$, and $H=\psi(U(\fh'))$ is the Hopf subalgebra of $E$ generated by $\fh'$. Finally, we apply \cite[Theorem~5.18, p.~244]{MM} to Lie algebras and Hopf algebras regarded as graded $\kk$-modules in the sense of \cite[p.~212]{MM} concentrated in degree $0$ (i.e.\ with $M_0=M$ and $M_m=0$ for $m>0$). For such objects the signs $(-1)^{pq}$ in the twisting morphism \cite[p.~213]{MM} and in the Lie product \cite[Definition~5.1, p.~235]{MM} are all equal to $1$, so the notions of \cite{MM} used here (Hopf algebras, primitive elements, Lie algebras and their enveloping algebras) coincide with the usual ones. Thus the universal enveloping algebra functor $U$ and the primitive element functor $P$ from loc.\ cit. define an equivalence between the category of Lie algebras and the category of primitively generated Hopf algebras: for every Lie algebra $\fg$ and every primitively generated Hopf algebra $B$, the canonical maps $\fg\to P(U(\fg))$ and $U(P(B))\to B$ are natural isomorphisms. Hence Hopf algebra isomorphisms $H \cong H'$ correspond to Lie algebra isomorphisms $P(H)\cong P(H')$. Consequently, $H\mapsto P(H)$ and $\fh'\mapsto U(\fh')$ are mutually inverse bijections between the $A$-complements of $E$ and the $L_0$-complements of $W_n$, compatible with isomorphism, therefore proving that $[U(W_n):U(L_0)]^f=[W_n:L_0]^f$. By Theorem~\ref{thm:A}(1), the $A$-complements of $E$ are, up to isomorphism, the enveloping algebras of the $n$-dimensional Lie algebras. The statement about $r$-deformations follows from \cite[Theorems~2.6 and~2.8]{AM13}, applied to the factorization $U(W_n)=U(L_0)\,U(\fh_0)$, i.e.\ to the $U(L_0)$-complement $U(\fh_0)$ of $U(W_n)$ obtained in the first part of the proof, with $r$ ranging over the deformation maps of the canonical matched pair of this factorization.
\end{proof}

\begin{remark}\label{prop:nohopfuniversal}
Theorem~\ref{thm:C} is the Hopf algebra counterpart of Theorem~\ref{thm:A} for universal enveloping algebras. A natural question that arises is whether we can find a general factorization $E=A H$ of Hopf algebras such that \emph{every} $n$-dimensional Hopf algebra is isomorphic to an $A$-complement of $E$ or, in light of \cite[Theorem~2.8]{AM13}, to an $r$-deformation of $H$. However, such a factorization does not exist in general. Indeed, recall from \cite[Theorem~2.6(2)]{AM13} that any $r$-deformation $H_r$ has a deformed multiplication while its comultiplication is the one underlying $H$. In other words, all $A$-complements of $E$ are isomorphic to $H$ as coalgebras. Therefore, a general factorization as above could only exist if all $n$-dimensional Hopf algebras had isomorphic coalgebras. Over a field of characteristic zero, this fails already in dimension $4$ as the group algebra $\kk C_4$ of the cyclic group $C_4$ and Sweedler's Hopf algebra $H_4=\kk\langle g,x\mid g^2=1,\ x^2=0,\ xg=-gx\rangle$ do not have isomorphic coalgebra structures.\\
Note, however, that since we work in characteristic zero, the enveloping algebras do fit the above pattern. Indeed, by \cite[Ch.~II, \S1, no.~5, Proposition~9, pp.~116--117]{Bourbaki} all enveloping algebras $U(\fh)$ with $\dim\fh=n$ have isomorphic underlying coalgebras, namely the
symmetric coalgebra $S(\kk^n)$, endowed with its canonical comultiplication.
\end{remark}

We conclude this section by illustrating Proposition~\ref{prop:DMcoord} and Theorem~\ref{thm:A} with some explicit examples, including low-dimensional Lie algebras and the Heisenberg Lie algebra.

\begin{examples}\label{ex:lowdim}
Throughout, $r\colon\fh_0\to L_0$ is a $\kk$-linear map and
\[
X_i=r(\partial_i)=\sum_qX_i^q\partial_q, \quad Y_i=\partial_i+X_i \quad {\rm for\,\, all}\quad i \in\{1,\dots,n\}.
\]
\begin{enumerate}[label=\textup{(\arabic*)},leftmargin=*]
\item \emph{Dimension one.} If $n=1$, then we have 
\[
W_1=\{a\,\partial_1 ~|~a\in\kk[[t_1]]\}, \quad L_0=\{a\,\partial_1~|~a(0)=0\}, \quad \fh_0=\kk\,\partial_1.
\]
A $\kk$-linear map $r\colon\fh_0\to L_0$ is uniquely determined by $X_1=X_1^1\partial_1$ with $X_1^1\in\fm$. As $\operatorname{span}_\kk\{Y_1\}$ is one-dimensional and therefore obviously a Lie subalgebra of $W_{1}$, we can conclude that every $\kk$-linear map $r\colon\fh_0\to L_0$ is a deformation map.
 
\item \emph{Dimension two.} If $n=2$ we denote by $\fh$ the non-abelian two-dimensional Lie algebra, with basis $\{e_1,e_2\}$ and $[e_1,e_2]=e_1$. The abelian Lie algebra can obviously be obtained from the trivial deformation map $r=0$. On the other hand, we provide below two different deformation maps realizing $\fh$.
 
(a) Let $X_1=0$ and $X_2=t_1\partial_1$ which implies $Y_1=\partial_1$ and $Y_2=\partial_2+t_1\partial_1$. Using \eqref{eq:bracket} we obtain
\[
[Y_1,Y_2]=[\partial_1,\,\partial_2+t_1\partial_1]=\partial_1(t_1)\,\partial_1=\partial_1=Y_1 .
\]
This proves that $\operatorname{span}_\kk\{Y_1,Y_2\}$ is a Lie subalgebra and therefore by Proposition~\ref{prop:DMcoord}(2) the $\kk$-linear map $r$ defined below is a deformation map
\[
r(\partial_1) = 0, \quad r(\partial_2) = t_{1}\partial_1 .
\]
Its structure constants are $c_{12}^1(r)=\big(\partial_1X_2^1-\partial_2X_1^1\big)(0)=\partial_1(t_1)=1$ and $c_{12}^2(r)=0$, so $[\partial_1,\partial_2]_r=\partial_1$. Furthermore, $e_i\mapsto\partial_i$, $i \in\{1, 2\}$, is an isomorphism between $\fh$ and $(\fh_0)_r$.
 
(b) Another deformation map can be constructed using the formal vector field representation $\rho$ of $\fh$, as in the proof of Theorem~\ref{thm:A}. We start by computing $\rho(e_1)$ and $\rho(e_2)$ using \eqref{eq:rho}. In the enveloping algebra $U(\fh)$ we have 
\[
e_2e_1=e_1e_2-[e_1,e_2]=e_1(e_2-1).
\]
Using induction yields $e_2^be_1=e_1(e_2-1)^b$ for all $b \in \NN$. Therefore, if $\alpha=(a,b)$
\[
E^{(\alpha)}e_1=\frac{e_1^ae_2^be_1}{a!\,b!}=\frac{e_1^{a+1}(e_2-1)^b}{a!\,b!},\qquad E^{(\alpha)}e_2=\frac{e_1^ae_2^{b+1}}{a!\,b!}.
\]
Expanding $(e_2-1)^b$, the element $E^{(\alpha)}e_1$ is a $\kk$-linear combination of the PBW monomials $e_1^{a+1}e_2^c$ with $c \in \NN$,  $c\le b$. Since $e_1^{a+1}e_2^c$ equals the PBW monomial $e_1$ only for $a=c=0$, its coefficient of $e_1$ is nonzero only for $a=0$, in which case it equals the constant term $(-1)^b/b!$ of $(e_2-1)^b/b!$. This shows that $\xi_1(E^{(\alpha)}e_1)=(-1)^b/b!$ if $a=0$ and $\xi_1(E^{(\alpha)}e_1)=0$ if $a\ge1$. On the other hand, its coefficient of $e_2$ is always $0$, because every monomial $e_1^{a+1}e_2^c$ contains $e_1$, and therefore $\xi_2(E^{(\alpha)}e_1)=0$ for all $\alpha$. Hence
\[
\rho(e_1)(t_1)=\sum_{b\ge0}\frac{(-1)^b}{b!}\,t_2^b,\quad\rho(e_1)(t_2)=0.
\]
Similarly, $E^{(\alpha)}e_2$ is a multiple of the single PBW monomial $e_1^ae_2^{b+1}$, so it never equals $e_{1}$ and it equals $e_2$ only for $a=b=0$. Hence
\[
\rho(e_2)(t_1)=0,\quad\rho(e_2)(t_2)=1.
\]
Now Lemma~\ref{lem:der} yields 
\[
\rho(e_1)=\big(\sum_{b\ge0}(-1)^bt_2^b/b!\big)\,\partial_1 =e^{-t_2}\partial_1 \quad {\rm and}\quad \rho(e_2)=\partial_2 .
\]
By the proof of Theorem~\ref{thm:A}(2) the corresponding deformation map is defined by $r(\partial_j)=\rho(e_j)-\partial_j$ for $j \in\{1, 2\}$. In other words, we have $X_1=(e^{-t_2}-1)\,\partial_1=\big(\sum_{b\ge1}(-1)^bt_2^b/b!\big)\,\partial_1$ and $X_2=0$.\\
The two deformation maps constructed here are shown to be conjugate by a formal change of coordinates in Example~\ref{ex:conj} (see also Theorem~\ref{thm:conjugacy}).
 
\item \emph{Dimension three.} Let $n=3$.
 
\emph{The Heisenberg Lie algebra.} Let $X_1=X_3=0$ and $X_2=t_1\partial_3$, so that $Y_1=\partial_1$, $Y_2=\partial_2+t_1\partial_3$ and $Y_3=\partial_3$. Then
\[
[Y_1,Y_2]=\partial_1(t_1)\,\partial_3=Y_3,\qquad[Y_1,Y_3]=0,\qquad[Y_2,Y_3]=0 .
\]
Now Proposition~\ref{prop:DMcoord}(2) shows that $r$ defined below is a deformation map
\[
r(\partial_1) = 0, \quad r(\partial_2) = t_{1}\partial_3, \quad r(\partial_3) = 0 .
\]
Furthermore, it can be easily seen that $\psi: \mathfrak{hs}_3 \to (\fh_0)_r$ given by $x_1\mapsto\partial_1$, $y_1\mapsto\partial_2$, $z\mapsto\partial_3$ is a Lie algebra isomorphism $\mathfrak{hs}_3\cong(\fh_0)_r$. This is the case $m=1$ of (4) below.
 
\emph{The family of Lie algebras $\fb_{\lambda}$.} For $\lambda\in\kk$, let $\fb_{\lambda}$ be the Lie algebra with basis $e_1,e_2,e_3$ and brackets $[e_3,e_1]=e_1$, $[e_3,e_2]=\lambda e_2$. Let $X_1=X_2=0$ and $X_3=-t_1\partial_1-\lambda t_2\partial_2$, so that $Y_1=\partial_1$, $Y_2=\partial_2$ and $Y_3=\partial_3-t_1\partial_1-\lambda t_2\partial_2$. A straightforward computation yields
\[
[Y_3,Y_1]=-\partial_1(-t_1)\,\partial_1= \partial_1 = Y_1,\qquad[Y_3,Y_2]=-\partial_2(-\lambda t_2)\,\partial_2= \lambda \partial_2 = \lambda Y_2,\qquad[Y_1,Y_2]=0 .
\]
Then $r$ defined below is a deformation map by Proposition~\ref{prop:DMcoord}(2):
\[
r(\partial_1) = 0, \quad r(\partial_2) = 0, \quad r(\partial_3) = -t_1\partial_1-\lambda t_2\partial_2 .
\]
Moreover, the $\kk$-linear map $\psi: \fb_{\lambda} \to (\fh_0)_r$ given by $e_i\mapsto\partial_i$ for $i \in\{1, 2, 3\}$ is a Lie algebra isomorphism.

\emph{The Lie algebra $\mathfrak{sl}_2(\kk)$.} Let $\{e,h,f\}$ be a $\kk$-basis of $\mathfrak{sl}_2(\kk)$, with 
\[
[h,e]=2e, \quad [h,f]=-2f, \quad [e,f]=h .
\]
Consider now $X_1=0$, $X_2=-2t_1\partial_1+2t_3\partial_3$ and $X_3=-t_1^2\partial_1+t_1\partial_2+2t_1t_3\partial_3$. For $Y_i=\partial_i+X_i$, a direct computation using \eqref{eq:bracket} gives
\[
[Y_2,Y_1]=2Y_1,\qquad[Y_2,Y_3]=-2Y_3,\qquad[Y_1,Y_3]=Y_2 .
\]
By Proposition~\ref{prop:DMcoord}(2), the map $r$ with $r(\partial_i)=X_i$ is a deformation map and the $\kk$-linear map $\psi\colon\mathfrak{sl}_2(\kk)\to(\fh_0)_r$ given by $e\mapsto\partial_1$, $h\mapsto\partial_2$, $f\mapsto\partial_3$ is a Lie algebra isomorphism. 
 
\item \emph{The Heisenberg Lie algebras $\mathfrak{hs}_{2m+1}$.} Let $m\ge1$, $n=2m+1$, and consider the Heisenberg Lie algebra $\mathfrak{hs}_{2m+1}$ defined in Section~\ref{sec:prelim}. We consider
\[
X_i=0,\qquad X_{m+i}=t_i\,\partial_{2m+1}\qquad(1\le i\le m),\qquad X_{2m+1}=0,
\]
which implies
\[
Y_i=\partial_i,\qquad Y_{m+i}=\partial_{m+i}+t_i\,\partial_{2m+1}\qquad(1\le i\le m),\qquad Y_{2m+1}=\partial_{2m+1}.
\]
A straightforward computation yields
\[
[Y_i,Y_j]=0, \quad [Y_i,Y_{m+j}]=\partial_i(t_j)\,\partial_{2m+1}=\delta_{ij}\,Y_{2m+1}, 
\]
\[
[Y_{m+i},Y_{m+j}]=Y_{m+i}(t_j)\,\partial_{2m+1}-Y_{m+j}(t_i)\,\partial_{2m+1}=0,
\]
for all $1\le i,j\le m$. Moreover $Y_{2m+1}$ commutes with all $Y_k$, because the coefficients of the $Y_k$ do not depend on $t_{2m+1}$. We can now conclude that $\operatorname{span}_\kk\{Y_1,\dots,Y_{2m+1}\}$ is a Lie subalgebra of $W_n$. Therefore, the $\kk$-linear map $r$ defined below is a deformation map by Proposition~\ref{prop:DMcoord}(2)
\[
r(\partial_{i})=0,\qquad r(\partial_{m+i})=t_i\,\partial_{2m+1}\qquad(1\le i\le m),\qquad r(\partial_{2m+1})=0.
\]
Moreover, the $\kk$-linear map $\psi: \mathfrak{hs}_{2m+1}\to (\fh_0)_r$ defined as follows
\[
x_i\mapsto\partial_i,\qquad y_i\mapsto\partial_{m+i},\qquad z\mapsto\partial_{2m+1}
\]
is a Lie algebra isomorphism. For $m=1$ we recover the deformation map of (3) realizing $\mathfrak{hs}_3$.
\end{enumerate}
\end{examples}

\begin{remark}
The two complements $\operatorname{span}_\kk\{\partial_1,\partial_2+t_1\partial_1\}$ and $\operatorname{span}_\kk\{e^{-t_2}\partial_1,\partial_2\}$ are different subspaces of $W_2$ (for instance, the $\partial_1$-coefficient of every element of the first one belongs to $\kk+\kk t_1$, so $e^{-t_2}\partial_1$ does not belong to it), so there is no conflict with the uniqueness in Theorem~\ref{thm:AM}(2), which asserts that each complement is the graph of exactly one deformation map. The two complements are isomorphic, and the two deformation maps are equivalent in the sense of Theorem~\ref{thm:AM}(3). The two deformation maps are conjugate by a formal change of coordinates; see Theorem~\ref{thm:conjugacy} and Example~\ref{ex:conj}.
\end{remark}

\section{The Lie coalgebra analogue}\label{sec:coalgebra}

We consider here the analogous theory for Lie coalgebras. Recall that a vector space $C$ together with a linear map $\delta\colon C\to C\otimes C$ is called a \emph{Lie coalgebra} over $\kk$ \cite[\S1, p.~4]{Michaelis} if the following conditions hold
\begin{equation}\label{eq:co-Jac}
\operatorname{Im}\delta\subseteq\operatorname{Im}(\Id-\tau)\qquad\text{and}\qquad (\Id+ \omega + \omega^2)\circ(\Id \otimes\delta)\circ\delta=0,
\end{equation}
where $\tau$ and $\omega$ denote the flip of $C^{\otimes2}$ and the cyclic permutation of $C^{\otimes3}$, respectively, defined by
\[
u\otimes v\mapsto v\otimes u, \qquad u\otimes v\otimes w\mapsto w\otimes u\otimes v.
\]
The second condition of \eqref{eq:co-Jac} is known as the \emph{co-Jacobi identity}. For $u,v\in C$ we write 
\[
u\wedge v=u\otimes v-v\otimes u\in\operatorname{Im}(\Id-\tau).
\]
When $C$ is finite-dimensional, $(C,\delta)$ is a Lie coalgebra if and only if its dual $C^*$ is a Lie algebra with the bracket given by
\begin{equation}\label{eq:Liecobracket}
[f,g](c)=(f\otimes g)(\delta(c)).
\end{equation}
Furthermore, the assignments $(C,\delta)\mapsto C^*$ and $\fh\mapsto\fh^*$ give a duality between the categories of finite-dimensional Lie coalgebras and finite-dimensional Lie algebras over $\kk$ (\cite[Example~1, p.~5]{Michaelis}).
Given a deformation map $r\colon\fh_0\to L_0$ with structure constants $c_{ij}^q(r)=(\partial_iX_j^q-\partial_jX_i^q)(0)$ as in Theorem~\ref{thm:A}, we denote by $\{\partial_1^*,\dots, \partial_n^*\}$ the basis of $\fh_0^*$ dual to $\{\partial_1,\dots,\partial_n\}$, and define the \emph{deformed cobracket} $\delta_r$ on $\fh_0^*\cong\kk^n$ by
\begin{equation}\label{eq:cobracket}
\delta_r(\partial_q^*)=\sum_{1\le k<l \le n}c_{kl}^q(r)\,\partial_k^* \wedge \partial_l^*.
\end{equation}
We have 
\[
\delta_r(\partial_q^*)(\partial_i\otimes\partial_j)=c_{ij}^q(r)= \partial_q^*\big([\partial_i,\partial_j]_r\big)\quad {\rm for\,\, all}\,\, i,j \in \{1,\dots, n\}.
\]
Indeed, for $i<j$ this is immediate from \eqref{eq:cobracket}, since $(\partial_k^*\wedge\partial_l^*)(\partial_i\otimes\partial_j)=\delta_{ki}\delta_{lj}-\delta_{kj}\delta_{li}$. For $i\geqslant j$ it follows from $c_{ji}^q(r)=-c_{ij}^q(r)$. This implies 
\begin{equation}\label{eq:Liecodual}
\delta_r(\zeta)(x\otimes y)=\zeta([x,y]_r), \quad {\rm for\,\, all}\,\, \zeta\in\fh_0^* \,\, {\rm and}\,\, x,y\in\fh_0 .
\end{equation}
Now by identifying $\fh_0^*\otimes\fh_0^*$ with $(\fh_0\otimes\fh_0)^*$ via $(f\otimes g)(x\otimes y)=f(x)g(y)$, we obtain that $\delta_r$ is the dual map of the linear map $[-,-]_r: \fh_0\otimes\fh_0\to\fh_0$. Hence $(\fh_0^*,\delta_r)$ is the Lie coalgebra dual to the Lie algebra $(\fh_0,[\cdot,\cdot]_r)$.
 
We record below the dual of Theorem~\ref{thm:A}. In particular, the classification of $n$-dimensional Lie coalgebras over $\kk$ mirrors the classification of $n$-dimensional Lie algebras, as the duality between their respective categories predicts. 

\begin{corollary}\label{cor:lie-coalg}
Every $n$-dimensional Lie coalgebra $(C,\delta)$ over $\kk$ is isomorphic to $(\fh_0^*,\delta_r)$ for some deformation map $r\colon\fh_0\to L_0$, and the isomorphism classes of $n$-dimensional Lie coalgebras over $\kk$ are in bijection with $\HA^2(\fh_0,L_0\mid(\rt,\lt))$. In particular, the number of isomorphism types of $n$-dimensional Lie coalgebras equals $[W_n:L_0]^f$.
\end{corollary}
 
\begin{proof}
Since $C$ is finite-dimensional, $(C^*,[\cdot,\cdot])$ is an $n$-dimensional Lie algebra with bracket given by \eqref{eq:Liecobracket}. By Theorem~\ref{thm:A}(2), there exists a deformation map $r\colon\fh_0\to L_0$ and a Lie algebra isomorphism $\phi\colon(\fh_0,[\cdot,\cdot]_r)\to (C^*,[\cdot,\cdot])$. We denote by $j_C\colon C\to C^{**}$ the linear isomorphism $j_C(c)(f)=f(c)$, and by $\phi^*\colon C\to\fh_0^*$ the composition of $j_C$ with the dual map $C^{**}\to\fh_0^*$, $\Lambda\mapsto\Lambda\circ\phi$, of $\phi$; explicitly, $\phi^*(c)(x)=\phi(x)(c)$ for $c\in C$ and $x\in\fh_0$. For all $c\in C$ and $x,y\in\fh_0$ we have
\begin{align*}
\big((\phi^*\otimes\phi^*)\delta(c)\big)(x\otimes y) &=\, (\phi(x)\otimes\phi(y))(\delta(c))\\
&\overset{\mathclap{(\ref{eq:Liecobracket})}}{=}\, [\phi(x),\phi(y)](c)\\
&=\, \phi([x,y]_r)(c)\\
&=\, \phi^*(c)([x,y]_r)\\
&\overset{\mathclap{(\ref{eq:Liecodual})}}{=}\, \delta_r\big(\phi^*(c)\big)(x\otimes y)
\end{align*}
where the third equality holds because $\phi\colon(\fh_0,[\cdot,\cdot]_r)\to (C^*,[\cdot,\cdot])$ is a Lie algebra homomorphism. Hence $(\phi^*\otimes\phi^*)\circ\delta=\delta_r\circ\phi^*$, i.e.\ $\phi^*\colon(C,\delta)\to(\fh_0^*,\delta_r)$ is an isomorphism of Lie coalgebras. The asserted bijection follows from the duality between finite-dimensional Lie algebras and Lie coalgebras, combined with Theorems~\ref{thm:A}(1) and~\ref{thm:AM}(3). The last assertion follows from Theorem~\ref{thm:A}(3).
\end{proof}

\section{Conjugacy of complements}\label{sec:conjugacy}

In this section we prove Theorem~C of the introduction, as Theorem~\ref{thm:conjugacy} and Corollary~\ref{cor:torsor}.
Recall that Cayley's theorem \cite[Example~1.3.3]{DM} has a uniqueness counterpart: two isomorphic regular subgroups $G,G'$ of $S_n$ are conjugate in $S_n$, and in fact by an element of the stabilizer $S_{n-1}$ of a point. Indeed, an isomorphism $\psi\colon G\to G'$ gives two transitive actions of $G$ on $\{1,\dots,n\}$, namely its natural action and the action induced by $\psi$, with trivial point stabilizers, which are equivalent by \cite[Lemma~1.6B]{DM}; an equivalence is a permutation $c$ with $\psi(x)=c^{-1}xc$ for all $x\in G$ \cite[p.~21]{DM}, and the proof of \cite[Lemma~1.6B]{DM} allows one to choose $c$ fixing any prescribed point.
We now prove the analogue for $W_n$: isomorphic $L_0$-complements are conjugate under formal changes of coordinates fixing the origin. This will allow us to describe the equivalence relation $\sim$ on deformation maps in terms of the ambient object.
 
Let $\operatorname{Aut}(R)$ be the group of $\kk$-algebra automorphisms of $R$. Each $\varphi\in\operatorname{Aut}(R)$ preserves the unique maximal ideal $\fm$, and the following conjugation map is a Lie algebra automorphism of $W_n$
\[
c_\varphi\colon W_n\to W_n,\qquad c_\varphi(D)=\varphi\circ D\circ\varphi^{-1}.
\]
For a subspace $V\subseteq W_n$ we write $c_\varphi(V)=\{\varphi\circ D\circ\varphi^{-1} ~|~ D\in V\}$. By Lemma~\ref{lem:der}(1) we have $D\in L_0$ if and only if $D(\fm)\subseteq\fm$ and therefore $c_\varphi(L_0)=L_0$. Consequently, for every $L_0$-complement $\fk$ of $W_n$, it follows that $c_\varphi(\fk)$ is also an $L_0$-complement, since $W_n=c_\varphi(L_0)\oplus c_\varphi(\fk)=L_0\oplus c_\varphi(\fk)$, and the restriction $c_\varphi|_{\fk}\colon\fk\to c_\varphi(\fk)$ is an isomorphism of Lie algebras. In the sequel we denote
\[
\operatorname{Aut}_1(R)=\{\varphi\in\operatorname{Aut}(R) ~|~ J(\varphi)=I_n\}.
\]
$\operatorname{Aut}_1(R)$ is a normal subgroup of $\operatorname{Aut}(R)$ as the kernel of the anti-homomorphism $\varphi\mapsto J(\varphi)$ from $\operatorname{Aut}(R)$ to $GL_n(\kk)$ (see Section~\ref{sec:Wn}). 
 
\begin{lemma}\label{lem:inverse}
Let $\varphi\in\operatorname{Aut}(R)$ and $D\in W_n$. Then 
\[
c_\varphi(D)(0)=J(\varphi)^{-1}D(0),
\]
where values at $0$ are regarded as column vectors in $\kk^n$ and $\partial_i(0)$ corresponds to the $i$-th standard basis vector $e_i$. 
\end{lemma}
 
\begin{proof}
By Lemma~\ref{lem:der}(1) every $D\in W_n$ can be written as $D=\sum_{j=1}^nD(t_j)\,\partial_j$. Then its value at the origin is $D(0)=\sum_{j=1}^nD(t_j)(0)\,\partial_j$, which corresponds to the column vector with entries $D(t_1)(0),\dots,D(t_n)(0)$. For $D=\partial_i$ the aforementioned entries are $\partial_i(t_j)(0)=\delta_{ij}$ and therefore $\partial_i(0)$ corresponds to $e_i$.
 
Now let $\varphi\in\operatorname{Aut}(R)$, $D\in W_n$ and $q\in\{1,\dots,n\}$. The $q$-th entry of $(\varphi \circ D \circ \varphi^{-1})(0)$ is $\big(\varphi(D(\varphi^{-1}(t_q)))\big)(0)$. Since $(\varphi(f))(0)=f(0)$ for all $f\in R$, as shown in Section~\ref{sec:Wn} before Lemma~\ref{lem:der}, it follows that the $q$-th entry of $(\varphi \circ D \circ \varphi^{-1})(0)$ is $(D(\varphi^{-1}(t_q)))(0)$. Again by Lemma~\ref{lem:der}(1) we can write $D(g)=\sum_{i=1}^nD(t_i)\,\partial_i g$, a finite sum of products of power series, where $g=\varphi^{-1}(t_q)$. Since evaluation at $0$ is linear and multiplicative, we obtain
\[
(D(g))(0)=\sum_{i=1}^nD(t_i)(0)\,(\partial_ig)(0),
\]
where $D(t_i)(0)$ is the $i$-th coordinate of the value $D(0)$. Since $\partial_it^\alpha$ has zero constant term unless $\alpha=\varepsilon_i$, the constant term $(\partial_ig)(0)$ of $\partial_ig$ is the coefficient of $t_i$ in $g=\varphi^{-1}(t_q)$. The latter is $J(\varphi^{-1})_{qi}$ by the definition of $J$ in Section~\ref{sec:Wn}, applied to the automorphism $\varphi^{-1}$, which preserves $\fm$. Thus the $q$-th entry of $(\varphi \circ D \circ \varphi^{-1})(0)$ is $\sum_{i=1}^nJ(\varphi^{-1})_{qi}\,D(t_i)(0)$, which is the $q$-th entry of $J(\varphi^{-1})D(0)$. Since $J(\varphi^{-1})=J(\varphi)^{-1}$ as noted in Section~\ref{sec:Wn}, we obtain $(\varphi \circ D \circ \varphi^{-1})(0)=J(\varphi)^{-1}D(0)$.
\end{proof}
We can now prove the main result of this section. Part (1) of the next theorem is inspired by, and can also be derived from, \cite[\S4, Theorem~1, p.~463]{Blattner69}, combined with a linear change of coordinates as in Lemma~\ref{lem:inverse}. Furthermore, that two realizations of the same Lie algebra are conjugate by a formal change of coordinates is also part of \cite[Theorem~III, p.~33]{GS}. We nevertheless provide a complete proof, following Blattner's construction, since Corollary~\ref{cor:torsor} relies on the precise formulation given here, involving $L_0$-complements and deformation maps.

\begin{theorem}\label{thm:conjugacy}
\begin{enumerate}[label=\textup{(\arabic*)}]
\item Let $\fh$ be an $n$-dimensional Lie algebra and $\rho\colon\fh\to W_n$ its formal vector field realization \eqref{eq:rho}. For every $L_0$-complement $\mathfrak k$ of $W_n$ and every Lie algebra isomorphism $\psi\colon\fh\to\mathfrak k$ there is a unique $\varphi\in\operatorname{Aut}(R)$ such that $c_\varphi\circ\rho=\psi$, i.e.\ $\varphi \circ \rho(x)\circ \varphi^{-1}=\psi(x)$ for all $x\in\fh$.
\item Two $L_0$-complements $\mathfrak k,\mathfrak k'$ of $W_n$ are isomorphic if and only if $\mathfrak k'=c_\varphi(\mathfrak k)$ for some $\varphi\in\operatorname{Aut}(R)$. Moreover, every Lie algebra isomorphism $\mathfrak k\to\mathfrak k'$ is the restriction $c_\varphi|_{\mathfrak k}\colon\mathfrak k\to\mathfrak k'$ of $c_\varphi$ for a unique $\varphi\in\operatorname{Aut}(R)$.
\item Let $r,r'$ be deformation maps, $Y_i=\partial_i+r(\partial_i)$ and $Y_i'=\partial_i+r'(\partial_i)$. Then $[-,-]_r=[-,-]_{r'}$ if and only if there exists some $\varphi\in\operatorname{Aut}_1(R)$ such that $c_\varphi(Y_i)=Y_i'$ for all $i \in \{1,\dots,n\}$. In this case $\varphi$ is uniquely determined by $r$ and $r'$.
\end{enumerate}
\end{theorem}
 
\begin{proof}
(1)  Throughout, we denote by $\{e_{1}, \dots, e_{n}\}$ the $\kk$-basis of $\fh$ and by $U = U(\fh)$ its universal enveloping algebra. Since $\psi\colon\fh\to\fk \subseteq\operatorname{End}_\kk(R)$ is a Lie algebra map, it extends uniquely to an algebra map $U \to\operatorname{End}_\kk(R)$ (\cite[Ch.~I, \S2, no.~1, Proposition~1]{Bourbaki}) denoted by $u\mapsto(f\mapsto u\cdot f)$. More precisely, we have
\begin{equation}\label{eq:algm}
x\cdot f=\psi(x)(f),\qquad {\rm for\,\, all}\,\, x\in\fh\,\, {\rm and}\,\, f\in R.
\end{equation}
Moreover, as $\psi\colon\fh\to\fk \subseteq W_n=\Der_\kk(R)$, each $\psi(x)$ is a derivation of $R$ and therefore the above action turns $R$ into a $U$-module algebra (\cite[Definition~4.1.1 and Example~4.1.8]{Montgomery}), i.e.\ for all $u\in U$ and $f,g\in R$,
\begin{equation}\label{eq:modalg}
u\cdot(fg)=\sum(u_{(1)}\cdot f)(u_{(2)}\cdot g),\qquad u\cdot1=\varepsilon(u)1.
\end{equation}
Therefore, the $\kk$-linear map
\[
\Psi\colon R\to U^*,\qquad\Psi(f)(u)=(u\cdot f)(0)
\]
is an algebra map, where $U^*$ is endowed with the convolution product. Indeed, the fact that $f\mapsto f(0)$ is an algebra map by Lemma~\ref{lem:der}(2) together with \eqref{eq:modalg} yields 
\[
\Psi(fg)(u)=(u\cdot(fg))(0)=\sum(u_{(1)}\cdot f)(0)\,(u_{(2)}\cdot g)(0)=(\Psi(f)*\Psi(g))(u),
\]
\[
\Psi(1)(u)=(u\cdot1)(0)=\varepsilon(u).
\] 
Moreover, for all $x\in\fh$, $u\in U$ and $f\in R$ we have
\[
\Psi(\psi(x)(f))(u)=\big((ux)\cdot f\big)(0)=\Psi(f)(ux)=\bigl(D_x(\Psi(f))\bigr)(u),
\]
where the first equality uses the definition of $\Psi$ together with \eqref{eq:algm} and $u\cdot(x\cdot f)=(ux)\cdot f$ (which holds because the action comes from an algebra map $U \to\operatorname{End}_\kk(R)$), the second is the definition of $\Psi$ applied to $ux\in U$, and the third is the definition of the right translation \eqref{eq:rtra}. As this holds for all $u\in U$ and $f\in R$, we obtain 
\begin{equation}\label{eq:comp10}
\Psi\circ\psi(x)=D_x\circ\Psi .
\end{equation}
Now let $\theta=\Phi\circ\Psi\colon R\to R$, with $\Phi$ defined by \eqref{eq:Phi}. Then $\theta$ is obviously an algebra map as a composition of such and, using the definition of $\rho$, we obtain
\begin{equation}\label{eq:comp20}
\theta\circ\psi(x)=\Phi\circ D_x\circ\Psi=(\Phi\circ D_x\circ\Phi^{-1})\circ\Phi\circ\Psi=\rho(x)\circ\theta,
\end{equation}
where the first equality uses the definition of $\theta$ and \eqref{eq:comp10}. Furthermore, \eqref{eq:Phicoef} applied to $\Psi(f)$ gives 
\[
\theta(f)(0)=\Phi(\Psi(f))(0)=\Psi(f)(1) = (1\cdot f)(0)=f(0)
\]
where the last equality holds because $1\in U(\fh)$ acts as the identity. Putting everything together, we arrive at 
\[
\theta(f)(0)=f(0).
\]
In particular, if $f\in\mathfrak m$ then $f(0)=0$ and the above equality gives $\theta(f)(0)=0$. This implies $\theta(f)\in\mathfrak m$, and therefore $\theta(\fm)\subseteq\fm$. 

Since $\theta(t_q)=\Phi(\Psi(t_q))$, the coefficient of $t_i$ in $\theta(t_q)$ is $\Psi(t_q)(e_i)$ by \eqref{eq:Phicoef}. Now the definition of $\Psi$ and \eqref{eq:algm} yield $\Psi(t_q)(e_i)=(e_i\cdot t_q)(0)=\psi(e_i)(t_q)(0)$. On the other hand, as $\theta(t_q)\in\mathfrak m$ we have $\theta(t_q)\equiv\sum_lJ(\theta)_{ql}t_l\pmod{\mathfrak m^2}$. Now recall that by its definition in Section~\ref{sec:Wn} the entry $J(\theta)_{qi}$ is the coefficient of $t_i$ in $\theta(t_q)$, which we have just computed to be $\psi(e_i)(t_q)(0)$. Therefore $J(\theta)_{qi}=\psi(e_i)(t_q)(0)$. Lemma~\ref{lem:der}(1), applied for $D=\psi(e_i) \in W_n$ gives $\psi(e_i)=\sum_q\psi(e_i)(t_q)\partial_q$, so the coordinates of $\psi(e_i)(0)$ (under the identification of Lemma~\ref{lem:inverse}) are $\psi(e_i)(t_q)(0)$ for $q \in \{1,\dots,n\}$, which we have proved to be $J(\theta)_{qi}$, i.e. the entries of the $i$-th column of $J(\theta)$. Since $\psi\colon\fh\to\mathfrak k$ is an isomorphism, $\{\psi(e_1),\dots,\psi(e_n)\}$ is a basis of $\mathfrak k$. By Lemma~\ref{lem:ev0}, the restriction $\mathrm{ev}_0|_{\mathfrak k}$ of the map $\mathrm{ev}_0\colon W_n\to\fh_0$, $\mathrm{ev}_0(D)=D(0)$, is injective, since $\mathfrak k$ is an $L_0$-complement. An injective linear map sends a basis to linearly independent vectors, so $\{\mathrm{ev}_0(\psi(e_1)) = \psi(e_1)(0),\dots,\mathrm{ev}_0(\psi(e_n)) = \psi(e_n)(0)\}$ are linearly independent. Under the identification of Lemma~\ref{lem:inverse} these are the $n$ columns of the $n\times n$ matrix $J(\theta)$, so $J(\theta)$ has rank $n$ and therefore it is invertible. By Lemma~\ref{lem:der}(3), $\theta$ is an automorphism, and $\varphi=\theta^{-1}$ satisfies 
\[
c_\varphi(\rho(x))=\theta^{-1}\circ\rho(x)\circ\theta=\psi(x), 
\] 
where the last equality uses \eqref{eq:comp20}. To conclude, we proved that $c_\varphi\circ\rho=\psi$, as desired.
 
For uniqueness, let $\varphi,\varphi'\in\operatorname{Aut}(R)$ with $c_\varphi\circ\rho=c_{\varphi'}\circ\rho=\psi$, and denote $\tau=\varphi^{-1} \circ\varphi'$. Then
\[
c_\tau\circ\rho=c_\varphi^{-1}\circ(c_{\varphi'}\circ\rho)=c_\varphi^{-1}\circ\psi=c_\varphi^{-1}\circ(c_\varphi\circ\rho)=\rho 
\]
and therefore $\tau\circ\rho(x)\circ\tau^{-1}=\rho(x)$, i.e.\ $\tau$ commutes with $\rho(x)$, for all $x\in\fh$. Hence it will suffice to show that an automorphism $\tau$ of $R$ which commutes with every $\rho(x)$, $x\in\fh$, is the identity. To this end, let $\tau'=\Phi^{-1}\circ\tau\circ\Phi$, an algebra automorphism of $U^*$. Since $\rho(x)=\Phi\circ D_x\circ\Phi^{-1}$ and $\tau$ commutes with $\rho(x)$, the map $\tau'$ commutes with $D_x$ for every $x\in\fh$. Hence, for $u=x_1\cdots x_k$ with $x_i\in\fh$, the linear map $D_u=D_{x_1}\circ\dots\circ D_{x_k}$ commutes with $\tau'$ and since such products span $U$, we can conclude that $\tau'$ commutes with $D_u$ for every $u\in U$.
 
Now the map $\alpha\mapsto\alpha(1)$ is an algebra map $U^*\to\kk$, since $\Delta(1)=1\otimes1$ gives $(\alpha*\beta)(1)=\alpha(1)\beta(1)$, and $\varepsilon(1)=1$. Furthermore, it is the only such algebra map: indeed, if $\chi\colon U^*\to\kk$ is another algebra map, then $\chi\circ\Phi^{-1}\colon R\to\kk$ is also an algebra map, hence equal to $g\mapsto g(0)$ by Lemma~\ref{lem:der}(2), so 
\[
\chi(\alpha)= (\chi \circ \Phi^{-1})\bigl(\Phi(\alpha)\bigr) = \Phi(\alpha)(0)=\alpha(1)
\]
where the last equality follows by \eqref{eq:Phicoef}. Since $\alpha\mapsto\tau'(\alpha)(1)$ is also an algebra map $U^*\to\kk$, we obtain $\tau'(\alpha)(1)=\alpha(1)$ for all $\alpha\in U^*$. Therefore, for $f\in U^*$ and $u\in U$,
\[
\tau'(f)(u)=\big(D_u\tau'(f)\big)(1)=\tau'(D_uf)(1)=(D_uf)(1)=f(u),
\]
where the first and last equalities are the definition of $D_u$, the second holds because $\tau'$ commutes with $D_u$, and the third is $\tau'(\alpha)(1)=\alpha(1)$ applied to $\alpha=D_uf$. Hence $\tau'=\Id$, and therefore $\tau=\Phi\circ\tau'\circ\Phi^{-1}=\Id$.
  
(2) If $\fk'=c_\varphi(\fk)$ for some $\varphi\in\operatorname{Aut}(R)$, then $c_\varphi|_{\fk}\colon\fk\to\fk'$ is an isomorphism of Lie algebras, as noted before Lemma~\ref{lem:inverse}.

Conversely, let $\fk,\fk'$ be two $L_0$-complements of $W_n$ and $\psi\colon\fk\to\fk'$ an isomorphism of Lie algebras. In particular, by Theorem~\ref{thm:A}(1) we have $\dim\fk=n$ and we may apply (1) with $\fh=\fk$. By a slight abuse of notation, we denote the formal vector field realization of $\fk$ with respect to a fixed basis by $\rho$ too.  Applying (1) to the isomorphisms $\Id_{\fk}\colon\fk\to\fk$ and $\psi\colon\fk\to\fk'$ yields unique $\varphi_1,\varphi_2\in\operatorname{Aut}(R)$ such that
\[
c_{\varphi_1}(\rho(z))=z,\qquad c_{\varphi_2}(\rho(z))=\psi(z)\qquad {\rm for \,\, all} \,\,z\in\fk.
\]
Having in mind that $c_{\varphi_1^{-1}}=c_{\varphi_1}^{-1}$ and setting $\varphi=\varphi_2 \circ \varphi_1^{-1}$ we obtain
\[
c_\varphi(z)=c_{\varphi_2}\big(c_{\varphi_1^{-1}}(z)\big)=c_{\varphi_2}(\rho(z))=\psi(z)\qquad {\rm for \,\, all} \,\,z\in\fk.
\]
This shows that $\psi=c_\varphi|_{\mathfrak k}$, and in particular $\mathfrak k'=\psi(\mathfrak k)=c_\varphi(\mathfrak k)$. We are left to prove the uniqueness of an automorphism $\varphi$ satisfying this property. To this end, let $\varphi'\in\operatorname{Aut}(R)$ be such that $c_{\varphi'}|_{\mathfrak k}=\psi$. This leads to
\[
c_{\varphi'\varphi_1}(\rho(z))=c_{\varphi'}\big(c_{\varphi_1}(\rho(z))\big)=c_{\varphi'}(z)=\psi(z)\quad {\rm for\,\, all}\,\, z\in \fk.
\]
By the uniqueness in (1) applied to $\psi$, we can conclude that $\varphi'\varphi_1=\varphi_2$. Therefore,  $\varphi'=\varphi$ as desired.  
 
(3) We denote $\fk=\widetilde{(\fh_0)}_r$ and $\fk'=\widetilde{(\fh_0)}_{r'}$. By Theorem~\ref{thm:AM}(1), both $\fk$ and $\fk'$ are $L_0$-complements of $W_n$, and $f_r\colon(\fh_0)_r\to\fk$ and $f_{r'}\colon(\fh_0)_{r'}\to\fk'$ are Lie algebra isomorphisms satisfying:
\[
f_r(\partial_i)=Y_i, \qquad f_{r'}(\partial_i)=Y_i', \,\,\,\, {\rm for\,\, all}\,\, i \in \{1,\dots,n\}.
\]
As noted before Proposition~\ref{prop:DMcoord}, $\{Y_1,\dots,Y_n\}$ and $\{Y_1',\dots,Y_n'\}$ are bases of $\fk$ and $\fk'$, respectively.
 
 Assume now that $[-,-]_r=[-,-]_{r'}$. Then $(\fh_0)_r=(\fh_0)_{r'}$ as Lie algebras and $\psi=f_{r'}\circ f_r^{-1}\colon\mathfrak k\to\mathfrak k'$ is a Lie algebra isomorphism satisfying $\psi(Y_i)=Y_i'$. By (2), there exists a unique $\varphi\in\operatorname{Aut}(R)$ such that $c_\varphi|_{\mathfrak k}=\psi$. Since $\{Y_1,\dots,Y_n\}$ is a basis of $\mathfrak k$, the condition $c_\varphi|_{\mathfrak k}=\psi$ is equivalent to $c_\varphi(Y_i)=Y_i'$ for all $i \in \{1,\dots,n\}$. Moreover, by Lemma~\ref{lem:inverse} we have:
 \[
J(\varphi)^{-1}Y_i(0)=c_\varphi(Y_i)(0)=Y_i'(0).
 \]
From \eqref{eq:Yval} we have $Y_i'(0)= Y_i(0) = \partial_i$ and by Lemma~\ref{lem:inverse}, $\partial_i$ corresponds to $e_i$, where $e_i\in\kk^n$ denotes the $i$-th standard basis vector. Therefore, the above equality comes down to $J(\varphi)^{-1}e_i=e_i$ for all $i \in \{1,\dots,n\}$. Therefore $J(\varphi)=I_n$ which proves that $\varphi\in\operatorname{Aut}_1(R)$.
 
 Conversely, suppose there exists $\varphi\in\operatorname{Aut}(R)$ such that $c_\varphi(Y_i)=Y_i'$ for all $i \in \{1,\dots,n\}$. Applying Proposition~\ref{prop:DMcoord}(2)(c) to $r$, and using that $c_\varphi$ is a Lie algebra automorphism of $W_n$, we obtain
\[
[Y_i',Y_j']=c_\varphi([Y_i,Y_j])=\sum_{q=1}^nc_{ij}^q(r)\,c_\varphi(Y_q)=\sum_{q=1}^nc_{ij}^q(r)\,Y_q'.
\]
On the other hand, Proposition~\ref{prop:DMcoord}(2)(c) for $r'$ gives 
\[
[Y_i',Y_j']=\sum_{q=1}^nc_{ij}^q(r')Y_q' .
\]
As $\{Y_1',\dots,Y_n'\}$ is a basis of $\fk'$, as shown above, we obtain $c_{ij}^q(r)=c_{ij}^q(r')$ for all $i,j,q \in \{1,\dots,n\}$. Now Proposition~\ref{prop:DMcoord}(1) gives:
\[
[\partial_i,\partial_j]_r=\sum_qc_{ij}^q(r)\partial_q=\sum_qc_{ij}^q(r')\partial_q=[\partial_i,\partial_j]_{r'} \qquad  {\rm for\,\, all} \,\,i,j \in \{1,\dots,n\},
\] 
and we can conclude by bilinearity that $[-,-]_r=[-,-]_{r'}$.
\end{proof}
 
\begin{corollary}\label{cor:torsor}
Let $(L_0,\fh_0,\rt,\lt)$ be the canonical matched pair of the factorization $W_n=L_0\oplus\fh_0$. The group $\operatorname{Aut}_1(R)$ acts on $\DM(\fh_0,L_0\mid(\rt,\lt))$ by
\[
(\varphi\cdot r)(\partial_i)=c_\varphi(Y_i^r)-\partial_i,
\]
where $Y_i^r=\partial_i+r(\partial_i)$. This action is free, and two deformation maps lie in the same orbit if and only if they have the same deformed bracket. Moreover, $\HA^2(\fh_0,L_0\mid(\rt,\lt))$ is in bijection with the set of $\operatorname{Aut}(R)$-conjugacy classes of $L_0$-complements of $W_n$.
\end{corollary}

\begin{proof}
For a given deformation map $r$ of the canonical matched pair defined in Proposition~\ref{prop:actions} we write $Y_i^r=\partial_i+r(\partial_i)$. By the discussion before Proposition~\ref{prop:DMcoord}, $\{Y_1^r,\dots,Y_n^r\}$ is a basis of the $L_0$-complement $\widetilde{(\fh_0)}_r$, and $Y_i^r(0)=\partial_i$ by \eqref{eq:Yval}. 

We start by proving that $\varphi\cdot r$ is a deformation map for all $\varphi\in\operatorname{Aut}_1(R)$. Let $\varphi\in\operatorname{Aut}_1(R)$ and denote $\mathfrak k=\widetilde{(\fh_0)}_r$. As noted before Lemma~\ref{lem:inverse}, $c_\varphi(\mathfrak k)$ is an $L_0$-complement of $W_n$ and $c_\varphi|_{\mathfrak k}$ is an isomorphism onto it. In particular, $\{c_\varphi(Y_1^r),\dots,c_\varphi(Y_n^r)\}$ is a basis of $c_\varphi(\mathfrak k)$. By Theorem~\ref{thm:AM}(2), $c_\varphi(\mathfrak k)=\widetilde{(\fh_0)}_{r'}$ for a unique deformation map $r'$. Now Lemma~\ref{lem:inverse} and $J(\varphi)=I_n$ give $c_\varphi(Y_i^r)(0)=J(\varphi)^{-1}Y_i^r(0)=\partial_i$. Thus $c_\varphi(Y_i^r)$ and $Y_i^{r'}=\partial_i+r'(\partial_i)$ are two elements of the $L_0$-complement $c_\varphi(\mathfrak k)$ with the same value $\partial_i$ at $0$, so they coincide by Lemma~\ref{lem:ev0}. Hence $r'(\partial_i)=c_\varphi(Y_i^r)-\partial_i=(\varphi\cdot r)(\partial_i)$ for all $i \in \{1,\dots,n\}$. This shows that $\varphi\cdot r=r'$ is a deformation map, and
\begin{equation}\label{eq:actqu}
Y_i^{\varphi\cdot r}=c_\varphi(Y_i^r)\qquad {\rm for\,\, all} \,\, i \in \{1,\dots,n\}.
\end{equation}
Next we prove that $\cdot$ is indeed an action. To start with, $c_{\Id}=\Id$ implies $\Id\cdot r=r$. Furthermore, if $\varphi,\chi\in\operatorname{Aut}_1(R)$ then \eqref{eq:actqu} and $c_{\varphi \circ \chi}=c_\varphi\circ c_\chi$ give
\[
Y_i^{\varphi\cdot(\chi\cdot r)}=c_\varphi\big(Y_i^{\chi\cdot r}\big)=c_\varphi\big(c_\chi(Y_i^r)\big)=c_{\varphi \circ \chi}(Y_i^r)=Y_i^{(\varphi \circ \chi)\cdot r} \quad {\rm for\,\, all}\,\, i \in \{1,\dots,n\}.
\]
Since a deformation map $s$ is determined by the elements $Y_i^s=\partial_i+s(\partial_i)$, we obtain $\varphi\cdot(\chi\cdot r)=(\varphi \circ \chi)\cdot r$. Assume now that $\varphi\cdot r=r$. Then \eqref{eq:actqu} implies $c_\varphi(Y_i^r)=Y_i^{r}$ for all $i \in \{1,\dots,n\}$. Since we also have $c_{\Id}(Y_i^r)=Y_i^r$, the uniqueness in Theorem~\ref{thm:conjugacy}(3), applied for $r'=r$, gives $\varphi=\Id$. This proves that the action is free.

If $r'=\varphi\cdot r$ with $\varphi\in\operatorname{Aut}_1(R)$, then $c_\varphi(Y_i^r)=Y_i^{r'}$ for all $i \in \{1,\dots,n\}$. Now Theorem~\ref{thm:conjugacy}(3) implies $[-,-]_r=[-,-]_{r'}$. Conversely, if $[-,-]_r=[-,-]_{r'}$, then by Theorem~\ref{thm:conjugacy}(3) there exists $\varphi\in\operatorname{Aut}_1(R)$ such that $c_\varphi(Y_i^r)=Y_i^{r'}$ for all $i \in \{1,\dots,n\}$. Then the definition yields $(\varphi\cdot r)(\partial_i)=c_\varphi(Y_i^r)-\partial_i=Y_i^{r'}-\partial_i=r'(\partial_i)$ for all $i \in \{1,\dots,n\}$. Hence $r'=\varphi\cdot r$, as desired. 

Finally, Theorem~\ref{thm:AM}(3) gives a bijection between $\HA^2(\fh_0,L_0\mid(\rt,\lt))$ and the set of isomorphism classes of $L_0$-complements of $W_n$ induced by $r\mapsto[\widetilde{(\fh_0)}_r]$. By Theorem~\ref{thm:conjugacy}(2), two $L_0$-complements $\mathfrak k,\mathfrak k'$ are isomorphic if and only if $\mathfrak k'=c_\varphi(\mathfrak k)$ for some $\varphi\in\operatorname{Aut}(R)$. Therefore, the isomorphism classes of $L_0$-complements are exactly their $\operatorname{Aut}(R)$-conjugacy classes, and the proof is now finished.
\end{proof}
In other words, the equivalence relation $\sim$, which in \cite{AM13} is defined abstractly through isomorphisms of the deformed Lie algebras, becomes conjugation by the group $\operatorname{Aut}(R)$, whose Lie algebra is (heuristically) $L_0$. This is exactly as for groups, where isomorphic regular subgroups are conjugate.

\begin{example}\label{ex:conj}
For $n=2$, Examples~\ref{ex:lowdim}(2) give two deformation maps $r,r'$ with the same deformed bracket, namely $r(\partial_1)=0$, $r(\partial_2)=t_1\partial_1$ and $r'(\partial_1)=(e^{-t_2}-1)\partial_1$, $r'(\partial_2)=0$, for which $Y_i=\partial_i+r(\partial_i)$ and $Y_i'=\partial_i+r'(\partial_i)$ are given by $Y_1=\partial_1$, $Y_2=\partial_2+t_1\partial_1$, and $Y_1'=e^{-t_2}\partial_1$, $Y_2'=\partial_2$. The $\kk$-algebra map $\varphi: R \to R$ given by $\varphi(t_1)=t_1e^{t_2}$, $\varphi(t_2)=t_2$ is an automorphism by Lemma~\ref{lem:der}(3), since $J(\varphi)=I_2$ and therefore $\varphi \in\operatorname{Aut}_1(R)$. A direct computation gives $c_\varphi(Y_i)=Y_i'$ for $i\in\{1,2\}$, and hence $\varphi\cdot r=r'$.
\end{example}

\section{Affine deformation maps and left-symmetric algebras}\label{sec:lsa}
In this section we consider the problem of identifying which Lie algebras can be obtained from deformation maps whose values are linear vector fields, i.e.\ vector fields whose coefficients are linear forms in $t_1,\dots,t_n$. We will see that the answer to this question involves a class of non-associative algebras, the \emph{left-symmetric} or \emph{pre-Lie} algebras. To start with, recall from Section~\ref{sec:Wn} that $W_n^{(0)}=\operatorname{span}_\kk\{t_i\partial_j ~|~ 1\le i, j\le n\}$ is the Lie algebra of linear vector fields and that $\mathfrak{aff}_n=W_n^{(-1)}\oplus W_n^{(0)}=\fh_0\oplus W_n^{(0)}$ denotes the Lie algebra of affine vector fields as defined after \eqref{eq:grading}. We introduce the following piece of terminology:

\begin{definition}\label{def:affine}
A deformation map $r\colon\fh_0\to L_0$ of the canonical matched pair $(L_{0},\, \fh_{0},\, \rt,\, \lt)$ is called \emph{affine} if $r(\fh_0)\subseteq W_n^{(0)}$.
\end{definition}

In other words, the deformation map $r$ is affine if the vector fields $r(\partial_1),\dots,r(\partial_n)$ are linear. In this case the corresponding $L_{0}$-complement $\widetilde{(\fh_0)}_r=\operatorname{span}_\kk\{\partial_i+r(\partial_i)\}$ is contained in $\mathfrak{aff}_n$.\\
Recall that a \emph{(non-associative) $\kk$-algebra} is a vector space $V$ with a bilinear product $V\times V\to V$, $(x,y)\mapsto x\cdot y$. The \emph{associator} of such an algebra $(V,\cdot)$ is the trilinear map $V\times V\times V\to V$,
\[(x,y,z)=(x\cdot y)\cdot z-x\cdot(y\cdot z).
\]
The algebra $(V,\cdot)$ is called \emph{right-symmetric} if 
\[
(x,y,z)=(x,z,y) \quad {\rm for\,\, all}\,\,x,y,z\in V.
\]
Similarly,  $(V,\cdot)$ is called \emph{left-symmetric} or \emph{pre-Lie} if 
\[
(x,y,z)=(y,x,z) \quad {\rm for\,\, all}\,\,x,y,z\in V.
\]
An important feature of both right- and left-symmetric algebras is that their commutator $[x,\, y] = x\cdot y-y\cdot x$ is a Lie algebra bracket on $V$ (\cite[\S1, Definition~1.1 and the subsequent discussion]{Burde}). We say that a Lie algebra $\fh$ \emph{admits a left-symmetric structure} if there exists a left-symmetric algebra structure $\bullet$ on $\fh$ with $[x,y]=x\bullet y-y\bullet x$ for all $x,y\in\fh$ (an \emph{affine structure} on $\fh$ in the terminology of \cite[Definition~2.30]{Burde}). Throughout, for a $\kk$-algebra $(V,\, \cdot)$ and a fixed $y \in V$ we denote by $R_y\colon x\mapsto x\cdot y$ the right multiplication by $y$; $R_y$ is obviously an element of $\mathfrak{gl}(V)$. The two notions of left- and right-symmetric algebras are related by the following (\cite[p.~324]{Burde}).

\begin{lemma}\label{lem:LR}
Let $(V,\, \bullet)$ be a $\kk$-algebra. Then $(V,\, \bullet)$ is a left-symmetric algebra if and only if $(V,\cdot)$ is right-symmetric, where $x\cdot y=- y\bullet x$ for $x,y\in V$.
\end{lemma}
 The Lie algebra $\mathfrak{aff}_n=W_n^{(0)}\oplus\fh_0$ of affine vector fields factorizes through its Lie subalgebras $W_n^{(0)}$ and $\fh_0$. Moreover, the actions of the corresponding canonical matched pair are induced by those of the factorization $W_n=L_0\oplus\fh_0$, described in Proposition~\ref{prop:actions}.

\begin{lemma}\label{lem:VA}
Let $(L_{0},\, \fh_{0},\, \rt,\, \lt)$ be the canonical matched pair \eqref{eq:matchpair} of the factorization $W_n=L_0\oplus\fh_0$. For all $x\in\fh_0$ and $a\in W_n^{(0)}$ we have
\[
x\rt a=0,\qquad x\lt a=[x,a].
\]
In particular, the canonical matched pair of the factorization $\mathfrak{aff}_n=W_n^{(0)}\oplus\fh_0$ is $(W_n^{(0)},\fh_0,\rt,\lt)$, with the actions restricted to $\fh_0\times W_n^{(0)}$. Moreover, the map
\[
\kappa\colon W_n^{(0)}\to\mathfrak{gl}(\fh_0),\qquad\kappa(a)=\operatorname{ad}_a|_{\fh_0},\quad {\rm i.e.}\quad\kappa(a)(x)=[a,x],
\]
is an isomorphism of Lie algebras.
\end{lemma}
 
\begin{proof}
Since $\fh_0=W_n^{(-1)}$, the grading \eqref{eq:grading} implies $[x,a]\in W_n^{(-1)}=\fh_0$. Therefore, the decomposition of $[x,a]$ in $W_n=L_0\oplus\fh_0$ has $L_0$-component $0$ and $\fh_0$-component $[x,a]$. Now by \eqref{eq:actions} these components are precisely $x\rt a$ and $x\lt a$, and our first claim is proved. 
 
In light of the above, $\operatorname{ad}_a$ maps $\fh_0$ into $\fh_0$ for all $a \in W_n^{(0)}$. This shows that $\kappa(a)\in\mathfrak{gl}(\fh_0)$ is well defined. Furthermore, since $a\mapsto\operatorname{ad}_a$ is a Lie algebra morphism by the Jacobi identity, and restriction to $\fh_0$ preserves commutators we obtain
\[
\kappa([a,b])=\operatorname{ad}_{[a,b]}|_{\fh_0}=[\operatorname{ad}_a,\operatorname{ad}_b]|_{\fh_0}=[\kappa(a),\kappa(b)],
\]
which proves that $\kappa$ is a Lie algebra morphism. We are left to prove that $\kappa$ is bijective. Since the vector fields $t_l\partial_q$, for $1\le l,q\le n$, form a basis of $W_n^{(0)}$, \eqref{eq:bracket} gives
\[
\kappa(t_l\partial_q)(\partial_i)=[t_l\partial_q,\partial_i]=-\partial_i(t_l)\,\partial_q=-\delta_{il}\,\partial_q \quad {\rm for \,\, all}\,\, i\in\{1,\dots,n\}.
\]
Hence $\kappa(t_l\partial_q)=-E_{ql}$, where $E_{ql}\in\mathfrak{gl}(\fh_0)$ maps $\partial_l$ to $\partial_q$ and $\partial_i$ to $0$ for $i\ne l$. As the $E_{ql}$ form a basis of $\mathfrak{gl}(\fh_0)$, the map $\kappa$ sends the basis $\{t_l\partial_q\}$ of $W_n^{(0)}$ to the basis $\{-E_{ql}\}$ of $\mathfrak{gl}(\fh_0)$, and we can conclude that $\kappa$ is bijective.
\end{proof}
To a linear map $r\colon\fh_0\to W_n^{(0)}$ we attach the following bilinear product on $\fh_{0}$
\begin{equation}\label{eq:prodr}
x\cdot y=x\lt r(y)=[x,r(y)]=-\kappa(r(y))(x)\qquad {\rm for\,\, all}\,\, x,y\in\fh_0.
\end{equation}
Consequently we have $R_y=-\kappa(r(y))$ for all $y \in \fh_{0}$. Conversely, as $\kappa$ was proved to be a Lie algebra isomorphism in Lemma~\ref{lem:VA}, every bilinear product $\cdot$ on $\fh_0$ arises in this way from a unique linear map $r\colon\fh_0\to W_n^{(0)}$ given by $r(y)=\kappa^{-1}(-R_y)$.
 
\begin{theorem}\label{thm:lsa}
Let $r\colon\fh_0\to W_n^{(0)}$ be a linear map and let $\cdot$ be the $\kk$-algebra structure given by \eqref{eq:prodr}. Then:
\begin{enumerate}[label=\textup{(\arabic*)}]
\item $[x,y]_r=x\cdot y-y\cdot x$ for all $x,y\in\fh_0$;
\item $r$ is a deformation map if and only if $(\fh_0,\cdot)$ is right-symmetric.
\end{enumerate}
Consequently, $r\mapsto\cdot$ is a bijection between the affine deformation maps $\fh_0\to L_0$ and the right-symmetric algebra structures on $\fh_0$, and the deformed Lie algebra $(\fh_0)_r$ is the commutator Lie algebra of the right-symmetric algebra $(\fh_0,\cdot)$.
\end{theorem}
 
\begin{proof}
(1) Using \eqref{eq:prodr} and having in mind that $\fh_0$ is abelian, \eqref{eq:defmap} comes down to
\[ 
[x,y]_r=[x,y]+x\lt r(y)-y\lt r(x)=x\cdot y-y\cdot x .
\]
 
(2) Combining \eqref{eq:defmapcond} and \eqref{eq:defmap} it follows that $r$ is a deformation map if and only if
\[
r([x,y]_r)=[r(x),r(y)]+x\rt r(y)-y\rt r(x)\qquad\text{for all }x,y\in\fh_0 .
\]
As we have $x\rt r(y)=y\rt r(x)=0$ by Lemma~\ref{lem:VA}, it follows that $r$ is a deformation map if and only if $r([x,y]_r)=[r(x),r(y)]$ for all $x,y$. Since $\kappa$ is a Lie algebra isomorphism, the latter holds if and only if $\kappa\big(r([x,y]_r)\big)=[\kappa(r(x)),\kappa(r(y))]$ for all $x,y \in\fh_0$. By \eqref{eq:prodr}, this condition comes down to $-R_{[x,y]_r}=[-R_x,-R_y]=R_x \circ R_y-R_y \circ R_x$. Thus, $r$ is a deformation map if and only if
\begin{equation}\label{eq:rhocond}
R_{[x,y]_r}=R_y \circ R_x-R_x \circ R_y\qquad\text{for all }x,y\in\fh_0 .
\end{equation}
By evaluating both sides of \eqref{eq:rhocond} at an arbitrary $z\in\fh_0$ and using (1) and bilinearity, the left-hand side comes down to 
\[
z\cdot(x\cdot y)-z\cdot(y\cdot x)
\]
while the right-hand side is 
\[
(z\cdot x)\cdot y-(z\cdot y)\cdot x.
\] 
To conclude, \eqref{eq:rhocond} holds if and only if $(z\cdot x)\cdot y-z\cdot(x\cdot y)=(z\cdot y)\cdot x-z\cdot(y\cdot x)$. The last condition is equivalent to $(z,x,y)=(z,y,x)$, for all $x,y,z\in\fh_0$, which is precisely the right-symmetry of $\cdot$.
 
Finally, by the discussion preceding the theorem, $r\mapsto\cdot$ is a bijection from the linear maps $\fh_0\to W_n^{(0)}$ to the bilinear products on $\fh_0$. By (2) this bijection restricts to a bijection between the affine deformation maps and the right-symmetric algebra structures on $\fh_0$. By (1), the corresponding product has commutator $[-,\,-]_{r}$. 
\end{proof}

\begin{corollary}\label{cor:aff}
Let $(\fh,\, [-,\,-])$ be an $n$-dimensional Lie algebra. Then the following are equivalent:
\begin{enumerate}[label=\textup{(\roman*)}]
\item $\fh\cong(\fh_0)_r$ for an affine deformation map $r\colon\fh_0\to L_0$;
\item $\fh$ is isomorphic to a $W_n^{(0)}$-complement of $\mathfrak{aff}_n$;
\item $\fh$ admits a left-symmetric structure;
\item there is a relative Rota--Baxter operator of weight zero $T\colon\fh_0\to\mathfrak{gl}(\fh_0)$ with respect to the left $\mathfrak{gl}(\fh_0)$-Lie module $(\fh_0,\triangleright)$, with the natural action $A\triangleright x=A(x)$, such that $(\fh,\, [-,\,-])\cong(\fh_0,[-,-]_T)$, where $[u,v]_T=T(u)v-T(v)u$.
\end{enumerate}
In particular, $[\mathfrak{aff}_n:W_n^{(0)}]^f$ is the number of isomorphism types of $n$-dimensional Lie algebras admitting a left-symmetric structure, and $[\mathfrak{aff}_n:W_n^{(0)}]^f=[W_n:L_0]^f$. Both indices are equal to $1$ for $n=1$, to $2$ for $n=2$, and to the cardinality $|\kk|$ of $\kk$ for $n\ge3$.
\end{corollary}
 
\begin{proof}
(i)$\Leftrightarrow$(ii). By Lemma~\ref{lem:VA}, the factorization $\mathfrak{aff}_n=W_n^{(0)}\oplus\fh_0$ inherits the canonical matched pair of $W_n=L_0\oplus\fh_0$ restricted to $\fh_0\times W_n^{(0)}$. Therefore, the deformation maps of the former are exactly the affine deformation maps of the latter, with the same deformed brackets. By Theorem~\ref{thm:AM}(1) and (2), applied to $\mathfrak{aff}_n=W_n^{(0)}\oplus\fh_0$, the $W_n^{(0)}$-complements of $\mathfrak{aff}_n$ are exactly the subspaces $\widetilde{(\fh_0)}_r$, where $r$ runs through the deformation maps of this factorization, and $\widetilde{(\fh_0)}_r\cong(\fh_0)_r$. As noted above, these $r$ are exactly the affine deformation maps, and therefore (i)$\Leftrightarrow$(ii).
 
(i)$\Rightarrow$(iii). Let $r$ be an affine deformation map and $\psi\colon\fh\to(\fh_0)_r$ an isomorphism of Lie algebras. Recall from Theorem~\ref{thm:lsa} that $(\fh_0)_r$ is the commutator Lie algebra of the right-symmetric product $\cdot$ of \eqref{eq:prodr}. Then $x\bullet y=-(y\cdot x)$ defines, by Lemma~\ref{lem:LR}, a left-symmetric algebra structure on $\fh_0$. Moreover, we have $x\bullet y-y\bullet x= -y\cdot x + x\cdot y=[x,y]_r$ and therefore $u\bullet' v=\psi^{-1}\big(\psi(u)\bullet \psi(v)\big)$ is a left-symmetric product on $\fh$ whose commutator is the bracket of $\fh$:
\[
u\bullet' v-v\bullet' u=\psi^{-1}\big(\psi(u)\bullet \psi(v)-\psi(v)\bullet \psi(u)\big)=\psi^{-1}\big([\psi(u),\psi(v)]_r\big)=\psi^{-1}\big(\psi([u,v])\big)=[u,v].
\]
Hence $\fh$ admits a left-symmetric structure.
 
(iii)$\Rightarrow$(i). Let $\circ$ be a left-symmetric product on $\fh$ with $x\circ y-y\circ x=[x,y]$ for all $x,y\in\fh$. Since $\dim\fh=n=\dim\fh_0$, there is a linear isomorphism $\psi\colon\fh\to\fh_0$. We transport $\circ$ and $[\cdot,\cdot]$ to $\fh_0$ by setting, for $x,y\in\fh_0$,
\[
x\bullet y=\psi\big(\psi^{-1}(x)\circ\psi^{-1}(y)\big),\qquad \{x,y\}=\psi\big([\psi^{-1}(x),\psi^{-1}(y)]\big).
\]
Then $\{-,\,-\}$ is a Lie bracket on $\fh_0$ and $\psi\colon (\fh,\, [-,\,-]) \to (\fh_0, \{-,\,-\})$ is an isomorphism of Lie algebras. Moreover, $\bullet$ is left-symmetric and its commutator is 
\[
x\bullet y-y\bullet x=\psi\big([\psi^{-1}(x),\psi^{-1}(y)]\big)= \{x,y\}.
\]
Now define $x\cdot y=-(y\bullet x)$ for $x,y\in\fh_0$; by Lemma~\ref{lem:LR}, $\cdot$ is right-symmetric, and its commutator is 
\[
x\cdot y-y\cdot x=x\bullet y-y\bullet x=\{x,y\}.
\]
By the bijection described before Theorem~\ref{thm:lsa}, there is a unique linear map $r\colon\fh_0\to W_n^{(0)}$ whose product \eqref{eq:prodr} is $\cdot$, namely $r(y)=\kappa^{-1}(-R_y)$, where $R_y(x)=x\cdot y$. Now Theorem~\ref{thm:lsa}(2) implies that $r$ is a deformation map, since $\cdot$ is right-symmetric. Moreover, as it takes values in $W_n^{(0)}$, it is affine. By Theorem~\ref{thm:lsa}(1), $[x,y]_r=x\cdot y-y\cdot x= \{x,y\}$ for all $x,y\in\fh_0$, i.e.\ $(\fh_0)_r=(\fh_0, \{-,\,-\})$. Hence $(\fh_0)_r\cong\fh$ via $\psi$, proving (i).

(iii)$\Leftrightarrow$(iv). This is the correspondence between $\mathcal O$-operators on $\mathfrak{gl}(V)$ with respect to the left $\mathfrak{gl}(V)$-Lie module $(V,\triangleright)$, $A\triangleright v=A(v)$, and left-symmetric structures on $V$ given in \cite[(3.4) and (3.11)--(3.12)]{Bai}. Explicitly, for a bilinear product $\bullet$ on $\fh_0$ with left multiplications $L_u(v)=u\bullet v$, the assignment $\bullet \mapsto(T\colon u\mapsto L_u)$ is a bijection from the bilinear products on $\fh_0$ onto the linear maps $\fh_0\to\mathfrak{gl}(\fh_0)$, and $[u,v]_T=T(u)v-T(v)u=u\bullet v-v\bullet u$. Evaluated at $w\in\fh_0$, the identity $[T(u),T(v)]=T\big(T(u)v-T(v)u\big)$ comes down to $u \bullet (v \bullet w)-v \bullet (u \bullet w)=(u \bullet v-v \bullet u)\bullet w$, which is precisely the left-symmetric identity. Hence $T$ is an $\mathcal O$-operator if and only if $\bullet$ is left-symmetric, and then $(\fh_0,[-,-]_T)$ is the commutator Lie algebra of $\bullet$. Transporting along a linear isomorphism $\fh\cong\fh_0$, as in the proof of (iii)$\Rightarrow$(i), this gives (iii)$\Leftrightarrow$(iv). Combining the above correspondences, the bijection between affine deformation maps and $\mathcal O$-operators is given by $r\mapsto T=\kappa\circ r$.

By Theorem~\ref{thm:AM}(3) and (ii)$\Leftrightarrow$(iii), $[\mathfrak{aff}_n:W_n^{(0)}]^f$ equals the number of isomorphism types of $n$-dimensional Lie algebras which admit a left-symmetric structure. On the other hand, $[W_n:L_0]^f$ is the number of all isomorphism types of $n$-dimensional Lie algebras by Theorem~\ref{thm:A}(3). Therefore, we have 
\[ [\mathfrak{aff}_n:W_n^{(0)}]^f\le[W_n:L_0]^f.
\]
Every $1$-dimensional Lie algebra admits the zero product as a left-symmetric structure, while every $2$-dimensional Lie algebra admits a left-symmetric structure by Example~\ref{ex:low}. Hence both indices are equal to $1$ for $n=1$ and to $2$ for $n=2$. Assume now that $n\ge3$. Since a Lie algebra structure on $\kk^n$ is determined by its $n^3$ structure constants and $\kk$ is infinite, we have
\[
[W_n:L_0]^f\le|\kk^{n^3}|=|\kk|.
\]
Now for each $\lambda\in\kk\setminus\{0\}$, the Lie algebra $\fh_\lambda=\fb_{\lambda}\times\kk^{n-3}$ admits a left-symmetric structure, where $\kk^{n-3}$ denotes the abelian Lie algebra of dimension $n-3$. Indeed, $\fb_{\lambda}$ admits a left-symmetric structure by Examples~\ref{ex:lowdim}(3) and (i)$\Rightarrow$(iii), while the abelian factor $\kk^{n-3}$ can be endowed with the zero product. Furthermore, as $\lambda\ne0$, the center of $\fb_{\lambda}$ is zero, so the center of $\fh_\lambda$ is $\kk^{n-3}$ and $\fh_\lambda/Z(\fh_\lambda)\cong \fb_{\lambda}$. Therefore, $\fh_\lambda\cong\fh_\mu$ implies $\fb_{\lambda}\cong \fb_{\mu}$. In order to decide when $\fb_{\lambda}\cong \fb_{\mu}$, we use the classification of $3$-dimensional solvable Lie algebras over an arbitrary field from \cite[\S4, p.~18]{deGraaf}. Among the Lie algebras considered in loc.\ cit. we have the Lie algebras $L^2$, $L^3_a$ and $L^4_b$, $a,b\in\kk$, with basis $\{x_1,x_2,x_3\}$ and nonzero brackets
\begin{align*}
L^2&\colon\quad[x_3,x_1]=x_1,\quad[x_3,x_2]=x_2,\\
L^3_a&\colon\quad[x_3,x_1]=x_2,\quad[x_3,x_2]=a\,x_1+x_2,\\
L^4_b&\colon\quad[x_3,x_1]=x_2,\quad[x_3,x_2]=b\,x_1 .
\end{align*}
Lie algebras belonging to different families are not isomorphic, and $L^3_a\cong L^3_b$ if and only if $a=b$ \cite[\S4, p.~18]{deGraaf}. For $\lambda=1$ we have $\fb_{1}=L^2$ while for $\lambda\ne1$, we consider $x_1=e_1+e_2$, $x_3=c\,e_3$ and $x_2=[x_3,x_1]=c\,(e_1+\lambda e_2)$, where $c=(1+\lambda)^{-1}$ if $\lambda\ne-1$ and $c=1$ if $\lambda=-1$. This is a basis of $\fb_{\lambda}$, since $e_1+e_2$ and $e_1+\lambda e_2$ are linearly independent, and $[x_1,x_2]=0$. Moreover, as $e_1+\lambda^2e_2=-\lambda(e_1+e_2)+(1+\lambda)(e_1+\lambda e_2)$, we have
\[
[x_3,x_2]=c^2(e_1+\lambda^2e_2)=-\lambda c^2\,x_1+c(1+\lambda)\,x_2 .
\]
Hence $\fb_{-1}\cong L^4_1$, and $\fb_{\lambda}\cong L^3_{a(\lambda)}$ with $a(\lambda)=-\lambda/(1+\lambda)^2$ for $\lambda\notin\{1,-1\}$. Thus $\fb_1$, $\fb_{-1}$ and the remaining $\fb_{\lambda}$ lie in three different families, and since $a(\lambda)=a(\mu)$ if and only if $(\lambda-\mu)(1-\lambda\mu)=0$, it follows that $\fb_\lambda\cong \fb_\mu$ implies $\mu\in\{\lambda,\lambda^{-1}\}$. Hence, the Lie algebras $\fh_\lambda$, $\lambda\in\kk\setminus\{0\}$, represent $|\kk|$ isomorphism types admitting a left-symmetric structure. Consequently,
\[
|\kk|\le[\mathfrak{aff}_n:W_n^{(0)}]^f\le[W_n:L_0]^f\le|\kk|,
\]
which proves that $[\mathfrak{aff}_n:W_n^{(0)}]^f= [W_n:L_0]^f = |\kk|$ and the proof is now finished.
\end{proof}

\begin{examples}\label{ex:semisimple}
\begin{enumerate}[label=\textup{(\arabic*)},leftmargin=*]
\item \emph{Semisimple Lie algebras.} Let $\fh$ be a semisimple Lie algebra of dimension $n\ge1$. Then $\fh$ admits no left-symmetric structure \cite[Corollaire~(21)]{Helmstetter}\footnote{\cite{Helmstetter} works over $\mathbb C$, but notes on pp.~17--18 that these results hold over any field of characteristic zero.} since $[\fh,\fh]=\fh$; see also \cite[proof of Lemma~3.47]{Burde}. Hence, by Corollary~\ref{cor:aff}, $\fh$ is not isomorphic to any $W_n^{(0)}$-complement of $\mathfrak{aff}_n$, and no affine deformation map realizes $\fh$. Consequently, if $r\colon\fh_0\to L_0$ is a deformation map with $(\fh_0)_r\cong\fh$, which exists by Theorem~\ref{thm:A}, then $r(\partial_i)\notin W_n^{(0)}$ for some $i$. For $\mathfrak{sl}_2(\kk)$ an explicit quadratic deformation map is given in Examples~\ref{ex:lowdim}(3) (see also Example~\ref{ex:low}).

\item \emph{Three-dimensional Lie algebras.} A $3$-dimensional Lie algebra admits a left-symmetric structure if and only if it is not simple (for complex Lie algebras we refer to \cite[\S3, and Theorem~3.19]{Bai09}): indeed, simple Lie algebras are excluded by (1), and a non-simple one is solvable by the Levi--Malcev theorem \cite[Ch.~I, \S6, no.~8, Theorem~5, p.~63]{Bourbaki}, since nonzero semisimple Lie algebras have dimension at least $3$. Moreover, a $3$-dimensional solvable Lie algebra has an abelian ideal $V$ of codimension one: indeed, its derived algebra is abelian, and if it is one-dimensional, spanned by $z$, we can take $V$ to be any $2$-dimensional subspace containing $z$ of the kernel of the linear form $c$ defined by $[x,z]=c(x)z$; if it is $2$-dimensional, we take $V=[\fh,\fh]$, and if it is zero, $\fh$ is abelian. Writing $\fh=V\oplus\kk e$, the product $e\circ v=[e,v]$ for $v\in V$, all other products of elements of $V\cup\{e\}$ being zero, is a left-symmetric structure on $\fh$ whose commutator is the bracket of $\fh$. Therefore, by Corollary~\ref{cor:aff}, the $3$-dimensional Lie algebras not isomorphic to a $W_3^{(0)}$-complement of $\mathfrak{aff}_3$ are exactly the simple ones.
\end{enumerate}
\end{examples}
Given a deformation map $r \colon\fh_0\to L_0$ of the canonical matched pair $(L_{0},\, \fh_{0},\, \rt,\, \lt)$, we define its \emph{linear truncation} as follows: for each $i\in\{1,\dots,n\}$, let $r^{(1)}(\partial_i)$ be the component of $r(\partial_i)$ in $W_n^{(0)}$; in other words, we consider the linear part of $r(\partial_i)$ extended linearly. Then $r^{(1)}$ is a linear map $\fh_0\to W_n^{(0)}$.
 
\begin{corollary}\label{cor:linearization}
Let $r\colon\fh_0\to L_0$ be a deformation map and $r^{(1)}$ its linear truncation. Then $[-,-]_{r^{(1)}}=[-,-]_r$. Moreover, $r^{(1)}$ is a deformation map if and only if the product $x\cdot y=x\lt r(y)$ on $\fh_0$ is right-symmetric.
\end{corollary}
 
\begin{proof}
By Proposition~\ref{prop:actions} we have $x\lt a=\sum_jx(a_j)(0)\partial_j$ and since $r(y)$ and $r^{(1)}(y)$ have the same linear part we obtain $x\lt r(y)=x\lt r^{(1)}(y)$ for all $x,y\in\fh_0$. Recall that the product  \eqref{eq:prodr} defined by $r^{(1)}$ is given by $x\cdot y = x\lt r^{(1)}(y)$. Now Theorem~\ref{thm:lsa}(1), applied to $r^{(1)}$ yields
\[
[x,y]_{r^{(1)}}=x\lt r^{(1)}(y)-y\lt r^{(1)}(x)=x\lt r(y)-y\lt r(x)=[x,y]_r,
\]
where the last equality holds by \eqref{eq:defmap}. By Theorem~\ref{thm:lsa}(2), applied to $r^{(1)}$, the linear map $r^{(1)}$ is a deformation map if and only if the product $x\cdot y= x\lt r^{(1)}(y) = x\lt r(y)$ is right-symmetric.
\end{proof}
The above result shows that the linear truncation is a deformation map precisely when $x\cdot y=x\lt r(y)$ is right-symmetric.
 
\begin{example}[Lie algebras with an invertible derivation]\label{ex:invder}
Let $D$ be an invertible derivation of the Lie algebra $\fh$, and define $x\bullet y=D^{-1}[x,Dy]$, i.e.\ $L_x=D^{-1} \circ \operatorname{ad}_x \circ D$. Then $\bullet$ is a left-symmetric structure on $\fh$ with commutator $[-,-]$: this is the structure constructed in the proof of \cite[Proposition~3.3]{Burde}, applied to the adjoint module and the nonsingular $1$-cocycle $D$, as in \cite[Corollary~3.4]{Burde}.
Indeed, since $D$ is a derivation,
\[
x\bullet y-y\bullet x=D^{-1}\big([x,Dy]-[y,Dx]\big)=D^{-1}\big(D[x,y]\big)=[x,y].
\]
Moreover, the left multiplications of $\bullet$ are $L_x=D^{-1}\circ\operatorname{ad}_x\circ D$, so the Jacobi identity gives 
\[
L_{[x,y]}=D^{-1} \circ \operatorname{ad}_{[x,y]} \circ D=D^{-1} \circ [\operatorname{ad}_x,\operatorname{ad}_y] \circ D=[L_x,L_y]
\] 
Since every bilinear product satisfies $(x,y,z)-(y,x,z)=\big(L_{x\bullet y-y\bullet x}-[L_x,L_y]\big)(z)$, and the right-hand side is zero by the previous identity, it follows that $\bullet$ is left-symmetric.
In particular, this applies to every positively graded Lie algebra $\fh=\bigoplus_{d\ge1}\fh_d$ by considering the invertible derivation defined by $D=d\cdot\Id$ on $\fh_d$ \cite[Corollary~3.5]{Burde}: for $x\in\fh_d$ and $y\in\fh_e$ we have $[x,y]\in\fh_{d+e}$, so $D[x,y]=(d+e)[x,y]=[Dx,y]+[x,Dy]$, and $D$ is invertible since all $d\ge1$.
\end{example}

\begin{example}[Dimensions $2$ and $3$]\label{ex:low}
Over any field, a $2$-dimensional Lie algebra is either abelian or isomorphic to the Lie algebra with $[e_1,e_2]=e_1$. Both are obtained from affine deformation maps: $r=0$, respectively $X_1=0$, $X_2=t_1\partial_1$ (see Examples~\ref{ex:lowdim}(2)). Hence
\[
[\mathfrak{aff}_2: W_2^{(0)}]^f=[W_2:L_0]^f=2 .
\]
For $n=3$ the situation is different. The Lie algebras $\fb_{\lambda}$ and the Heisenberg Lie algebra $\mathfrak{hs}_3$ come from affine deformation maps as it can be seen in Examples~\ref{ex:lowdim}(3), but $\mathfrak{sl}_2(\kk)$ does not. A quadratic deformation map realizing $\mathfrak{sl}_2(\kk)$ is given in Examples~\ref{ex:lowdim}(3). The linear truncation of this $r$, obtained by dropping the two quadratic terms $-t_1^2\partial_1$ and $2t_1t_3\partial_3$, has the same deformed bracket by Corollary~\ref{cor:linearization}. However, the truncation of $r$ is not a deformation map since otherwise it would be an affine deformation map realizing $\mathfrak{sl}_2(\kk)$, contradicting Examples~\ref{ex:semisimple}(1). Finally, $\mathfrak{sl}_2(\kk)$ is isomorphic to an $L_0$-complement of $W_3$, but it is not isomorphic to any $W_3^{(0)}$-complement of $\mathfrak{aff}_3$.
\end{example}

\subsection*{Acknowledgements}
We used Claude (Anthropic, Claude Opus~5.5) during the development of the paper to assist in a preliminary literature check, to explore possible formulations and proof strategies, and to proofread the manuscript. The author takes full responsibility for the resulting work.

\Addresses

\end{document}